\documentclass[12pt,a4paper,reqno]{amsart}
\usepackage[utf8]{inputenc}
\usepackage[T1]{fontenc}
\usepackage{amsmath}
\usepackage{amsfonts}
\usepackage{amssymb}
\usepackage{mathtools}
\usepackage{graphicx}
\usepackage{xcolor}
\usepackage{comment}
\usepackage{tikz-cd}
\usepackage[left=3cm,right=3cm,bottom=2.8cm,top=2.8cm]{geometry}
\usepackage{calrsfs}
\usepackage{hyperref}
\usepackage{enumitem}
\usepackage{hyperref}
\hypersetup{
	colorlinks=true,
	linkcolor=blue,
	citecolor=blue,      
	urlcolor=black,
	linktocpage=true
}
\newtheorem{theorem}{Theorem}[section]
\newtheorem{proposition}[theorem]{Proposition}
\newtheorem{lemma}[theorem]{Lemma}
\newtheorem{corollary}[theorem]{Corollary}
\newtheorem{definition}[theorem]{Definition}
\newtheorem{definition-proposition}[theorem]{Definition-Proposition}
\newtheorem{conjecture}[theorem]{Conjecture}
\newtheoremstyle{boldremark}% <name>
{3pt}   % Space above
{3pt}   % Space below
{\normalfont} % Body font
{}      % Indent amount
{\bfseries} % Theorem head font (bold)
{.}     % Punctuation after theorem head
{.5em}  % Space after theorem head
{}      % Theorem head spec
\theoremstyle{boldremark}
\newtheorem{remark}[theorem]{Remark}
\newtheorem{example}[theorem]{Example}
\newtheorem{notation}[theorem]{Notation}
\numberwithin{equation}{section}

\DeclareMathAlphabet{\pazocal}{OMS}{zplm}{m}{n}

\def\N{\mathbb{N}}
\def\Z{\mathbb{Z}}
\def\Q{\mathbb{Q}}

\def\C{\mathbb{C}}
\def\Kt{K[\! [t] \!]}

\def\ft{\widetilde{f}}
\def\A{\mathbb{A}}
\def\Spec{\operatorname{Spec}}

\renewcommand{\O}{\mathcal{O}}
\def\I{\mathcal{I}}

\def\red{\mathrm{red}}
\def\sing{\mathrm{sing}}
\def\norm{\mathrm{norm}}
\renewcommand{\L}{\mathcal{L}}
\def\X{\mathcal{X}}

\def\gt{\widetilde{\gamma}}

\def\CC{\mathcal{C}}

\def\Yt{\widetilde{Y}}

\def\lcm{\mathrm{lcm}}

\def\Et{\widetilde{E}}

\def\E{\mathcal{E}}

\def\p{\mathfrak{p}}
\def\q{\mathfrak{q}}
\def\m{\mathfrak{m}}
\def\qb{\overline{\mathfrak{q}}}
\def\a{\mathfrak{a}}

\def\Exc{\operatorname{Exc}}
\def\Bl{\mathrm{Bl}}
\def\dom{\operatorname{dom}}
\def\Proj{\operatorname{Proj}}
\renewcommand{\P}{\mathbb{P}}
\def\Yb{\breve{Y}}
\def\hb{\breve{h}}
\def\Cb{\breve{\mathcal{C}}}
\def\Eb{\breve{E}}
\def\Fb{\breve{F}}
\def\etab{\breve{\eta}}

\def\An{\overline{A}}
\def\Xt{\widetilde{X}}

\def\sat{\mathrm{sat}}
\def\Xb{\overline{X}}
\def\Ybb{\overline{Y}}
\def\Db{\overline{D}}
\def\Ebb{\overline{E}}
\def\CCb{\overline{\mathcal{C}}}
\def\Cbb{\overline{C}}
\def\edim{\operatorname{edim}}

\title{The classical Nash problem implies the embedded Nash problem}
\author{Javier de la Bodega}
\date{}
\begin{document}
	\maketitle
	
	\begin{abstract}
		We use the cyclic covering trick to show that the classical Nash problem implies the embedded Nash problem. We exploit this connection to obtain new results on the embedded Nash problem from previous advances on the classical Nash problem. In particular, we introduce cycloterminal valuations and, building on the work of de Fernex and Docampo on terminal and Nash valuations, prove that cycloterminal valuations are contact valuations. We also investigate the relationship between cycloterminal and dlt valuations. As a second application, we solve the embedded Nash problem for surfaces as a consequence of the solution of the classical Nash problem for surfaces by Fernández de Bobadilla and Pe Pereira. We emphasize that, in the embedded setting, the ambient variety is not assumed to be smooth.
	\end{abstract}
	
	\section{Introduction}
	
	The existence of resolutions of singularities in characteristic zero established by Hironaka \cite{Hironaka64} in 1964 was one of the major advances in algebraic geometry and singularity theory in the 20th century. Despite their existence in characteristic zero, resolution of singularities of an algebraic variety $X$ are far from being unique. Based on this observation, in 1968 Nash \cite{Nash95} addressed the following question, which was not published until 1995:
	
	\begin{center}
		"What do all resolutions of singularities of $X$ have in common?"
	\end{center}
	
	This vague question can be made precise with the notion of \emph{essential valuation}, that is, a divisorial valuation on $X$ whose center at \emph{any} resolution of singularities $h: Y \to X$ is a generic point of the inverse image by $h$ of the singular locus of $X$.
	
	The novelty Nash introduced was the use of \emph{arcs}, that is, morphisms from the formal disk $\Spec \Kt$ to $X$. More precisely, he considered arcs centered in the singular locus of $X$ — the set of such arcs is now referred to as the \emph{Nash space} of $X$. Nash noticed that a fat irreducible component of this space gives rise to an essential valuation on $X$. Today essential valuations obtained in this way are known as \emph{Nash valuations}, and Nash asked which essential valuations are of this type. This problem is known as the \emph{(classical) Nash problem}. When $X$ is a surface, he also conjectured that every essential valuation is Nash, but he did not expect the same to hold in higher dimensions.
	
	Even though the Nash problem has not yet been completely solved, important advances have been made in the last decades. Among the most remarkable results are: \cite{Chen23}, \cite{deFernex13}, \cite{dFD16}, \cite{dFW24}, \cite{dFW26}, \cite{DN17}, \cite{BP12}, \cite{GP07}, \cite{IK03}, \cite{JK13}, \cite{LJR12}, \cite{Petrov09}, \cite{PPP08}. In this paper we will focus on the following two:
	\begin{enumerate}
		\item In 2012 Fernández de Bobadilla and Pe Pereira \cite{BP12} showed in characteristic zero that the sets of Nash and essential valuations coincide for surfaces, verifying Nash's original insight. Their proof was based on a previous topological interpretation of the Nash problem for surfaces by Fernández de Bobadilla \cite{Bobadilla12}, and it combined algebro-geometric and topological arguments.
		\item In 2016 de Fernex and Docampo \cite{dFD16} showed in characteristic zero that \emph{terminal valuations}, that is, divisorial valuations coming from minimal models of $X$ in the sense of the minimal model program, are Nash. This extended the result of Fernández de Bobadilla and Pe Pereira to higher dimensions, and provided a purely algebraic version of their original proof.
	\end{enumerate}
	
	The proofs of (1) and (2) are based on Reguera's \emph{curve selection lemma for arc spaces} \cite{Reguera06}, and in turn, the idea of using wedges to address the Nash problem is due to Lejeune-Jalabert \cite{Lejeune-Jalabert80}.
	
	Given a (possibly singular) algebraic variety $X$ and a closed subvariety $Z$ of $X$, one could pose a similar question to the one above:
	\begin{center}
		"What do all embedded resolutions of singularities of $(X,Z)$ have in common?"
	\end{center}
	
	To address this question analogously to the classical one, the Nash space has to be replaced by \emph{contact loci}. For each positive integer $m$, the $m$-contact locus of $(X,Z)$ is the set of arcs of $X$ centered in the singular locus of $Z$ whose intersection number with $Z$ is $m$. One can show that each fat irreducible component of the $m$-contact locus gives rise to an \emph{$m$-essential} valuation of $(X,Z)$, that is, a divisorial valuation $v$ on $X$ such that $v(Z) = m$ and whose center at \emph{any} embedded resolution of singularities $h: Y \to X$ of $(X,Z)$ is the generic point of a stratum of the stratification that the snc divisor $h^{-1}(Z)$ defines. An $m$-essential valuation on $X$ obtained in this way is called an \emph{$m$-contact valuation} of $(X,Z)$. The \emph{embedded Nash problem}, suggested for the first time in 2004 by Ein, Lazarsfeld and Musta\c t\u a \cite{ELM04}, asks which $m$-essential valuations of $(X,Z)$ are $m$-contact.
	
	%The major breakthrough in the embedded Nash problem was done by Budur et al. \cite{BdlB+24} in 2024. In this paper we will focus on the following two results of loc. cit.:
	
	The embedded Nash problem was addressed in depth in 2024 by Budur et al. \cite{BdlB+24}. In this paper we will focus on the following two results of loc. cit.:
	
	\begin{enumerate}
		\item The solution of the embedded Nash problem when $X$ is a smooth complex surface and $Z$ is an unibranch reduced curve. The proof combined algebro-geometric and topological arguments related to the Milnor fiber of the curve. It is worth noting that contrary to the classical Nash problem for surfaces, the set of $m$-contact valuations may not coincide with the set of $m$-essential valuations of $(X,Z)$.
		\item When $X$ is a smooth complex variety and $Z$ is a reduced effective divisor, \emph{dlt (divisorial log terminal) $m$-valuations} of $(X,Z)$, that is, divisorial $m$-valuations coming from dlt models of $(X,Z)$ in the sense of the minimal model program, are $m$-contact.
	\end{enumerate}
	
	Apart from loc. cit., the embedded Nash problem has also been solved in the following important cases: hyperplane arrangements \cite{BT22}, semihomogeneous hypersurfaces \cite{dLPH25} and the toric case \cite{Ishii04}. 
	
	Despite their similarity, at first sight the classical and embedded Nash problems do not seem to be related from a strict mathematical point of view. In this paper we show this is not the case, and use the \emph{cyclic covering trick} to build a bridge between the two problems, proving that the classical Nash problem implies, under mild assumptions, the embedded Nash problem. This is the main result of the paper, Theorem \ref{main1}.
	
	The idea can be summarized more precisely as follows. Fix a positive integer $m$, and assume that the characteristic of the base field does not divide $m$. %and that it contains all $m$-th roots of unity.
	Suppose furthermore that the embedding of $Z$ in $X$ is regular (e.g. if $Z$ is an effective Cartier divisor), and that $Z$ contains the singular points of $X$. Take an \emph{$m$-separating} embedded resolution of singularities $h: Y \to X$ of $(X,Z)$, that is, the inequality $v_E(Z)+v_F(Z) > m$ is satisfied for every pair of different components $E$ and $F$ of $h^{-1}(Z)$. This implies that an $m$-contact valuation of $(X,Z)$ will be of the form $v = \frac{m}{v_E(Z)}v_E$ for some divisor $E$ on $Y$ such that $v_E(Z)$ divides $m$ and $h(E)$ is contained in the singular locus of $Z$. The goal is to effectively determine which are such divisors $E$.
	
	The fact that the embedding of $Z$ in $X$ is regular allows us to reduce the study of contact loci to the case of $Z$ being an effective Cartier divisor (Proposition \ref{blow-up-isom}), and due to the local nature of the embedded Nash problem, one can in fact assume that $Z$ is a principal effective Cartier divisor. Take an invertible meromorphic function $f \in \O(X)$ defining $Z$, and consider the cyclic cover $X_{f,m} \to X$ given locally by
	\[\Spec \frac{A[z]}{\langle z^m-f \rangle} \longrightarrow \Spec A.\]
	The cover comes with a natural function $z \in \O(X_{f,m})$ and an action of the $m$-th roots of unity. This construction appears frequently in algebraic geometry, see for instance \cite{EV92}.
	
	Using the language of logarithmic geometry and the desingularization algorithm for log regular log schemes, one constructs a (noncanonical) embedded resolution of singularities $\hb: \Yb \to X_{f,m}$ of $(X_{f,m},V(z))$ from $h$. For this purpose, all the needed data is encoded in the \emph{Mumford space} of $(Y,h^\flat(f))$ (Definition \ref{Mumford}), which describes the combinatorics of the \emph{Denef-Loeser covers} $\widetilde{\E}^\circ \to \E^\circ$ of $(Y,h^\flat(f))$. This is a direct generalization of the surface case by Némethi \cite{Nemethi00}.
	
	Then, one shows the embedded Nash problem of the $m$-contact locus of $(X,V(f))$ is equivalent to the embedded Nash problem of the 1-contact locus of $(X_{f,m}, V(z))$ (Lemma \ref{p_infty}). Moreover, as $V(f)$ contains the singular locus of $X$, the 1-contact locus of $(X_{f,m},V(z))$ is an open subset of the Nash space of $X_{f,m}$ (Lemma \ref{open}). In particular, one obtains that given a divisor $E$ on $Y$ such that $v_E(f)$ divides $m$ and $h(E)$ is contained in the singular locus of $V(f)$, and $\Eb$ is a divisor on $\Yb$ over $E$, then $v_{\Eb}(z) = 1$ and $\frac{m}{v_E(f)}v_E$ is an $m$-contact valuation of $(X,V(f))$ if and only if $v_{\Eb}$ is a Nash valuation of $X_{f,m}$.
	
	Altogether, we can summarize our main theorem as
	\begin{center}
		"The classical Nash problem for $X_{f,m}$ implies the embedded \\
		Nash problem for the $m$-contact locus of $(X,V(f))$".
	\end{center}
	
	This connection allows us to transfer results on the classical Nash problem to the embedded setting. First, we introduce a new family of divisorial valuations, named \emph{$m$-cycloterminal} valuations, that is, valuations that become terminal after applying the cyclic covering trick. In characteristic zero, these will be $m$-contact valuations as a consequence of the work of de Fernex and Docampo on terminal valuations and the classical Nash problem. We also explore their connection to dlt $m$-valuations, and show that dlt $m$-valuations are $m$-cycloterminal when $m$ is sufficiently divisible. As a second application, we solve the embedded Nash problem when $X$ is a surface as a corollary of the solution of the classical Nash problem for surfaces by Fernández de Bobadilla and Pe Pereira. In fact, in this case $m$-contact valuations coincide with $m$-cycloterminal valuations. This generalizes the result of \cite{BdlB+24} by allowing $X$ to have arbitrary singularities, and the new proof is purely algebraic in nature.
	
	The structure of the paper is as follows. In Section \ref{covering} we study the cyclic cover and the properties we will need for the embedded Nash problem. We then use this construction to establish a connection between the classical and the embedded Nash problem. In the last section, we apply this construction in two directions: we introduce cycloterminal valuations and solve the embedded Nash problem for surfaces
	
	Finally, it is important to highlight that contact loci do not only arise in the context of the embedded Nash problem. They play a central role in the \emph{motivic monodromy conjecture} \cite{DL98} and the \emph{arc-Floer conjecture} \cite{BBLN22}, in which understanding the geometry of contact loci becomes essential. From this point of view, the embedded Nash problem addresses the first issue: contact loci are typically not irreducible, and it aims to understand their irreducible components in terms of resolutions of singularities. For instance, solving the embedded Nash problem for plane curve singularities was an indispensable first step to prove the arc-Floer conjecture for plane curves by de Lorenzo Poza and the author \cite{dlBdL26}.
	
	\vspace{1em}
	\noindent
	\textbf{Acknowledgments.} The debt I owe András Némethi for pointing out to me the potential connection between contact loci and the cyclic cover cannot be overestimated. I am also grateful to Eduardo de Lorenzo Poza, Roi Docampo, Javier Fernández de Bobadilla, María Pe Pereira and Wim Veys for interesting discussions around the classical and embedded Nash problems. This research was partially supported by NKFIH Grant "Élvonal (Frontier)" KKP 144148.
	
	%\section{The cover $X_{f,m}$}
	\section{The cyclic cover} \label{covering}
	
	\noindent
	In this section we fix a scheme $X$, a function $f \in \O(X)$, and a positive integer $m$.
	
	\subsection{Definition and first properties} \label{covering-def}
	
	Consider the morphisms
	\begin{align*}
		f: X & \longrightarrow \A_w^1 = \Spec \Z[w], \\
		m: \Spec \Z[z] = \A_z^1 & \longrightarrow \A_w^1 = \Spec \Z[w],
	\end{align*}
	induced respectively by the ring homomorphisms
	\begin{alignat*}{2}
		\Z[w] &\longrightarrow \O(X), \quad & w &\longmapsto f, \\
		\Z[w] &\longrightarrow \Z[z], \quad & w &\longmapsto z^m.
	\end{alignat*}
	The morphisms $f$ and $m$ form the fiber product
	\[
	X_{f,m} = X \times_{\A_w^1} \A_z^1.
	\]
	We will consider the projections $p: X_{f,m} \to X$ and $z: X_{f,m} \to \A^1_z$. The latter will also be thought of as a function $z \in \O(X_{f,m})$.
	
	\begin{proposition} \label{projection}
		The projection $p$ is finite, faithfully flat and of finite presentation. If the integer $m$ is invertible in $\O(X)$, then the restriction of $p$ to $X_{f,m}-V(z)$ is étale.
	\end{proposition}
	\begin{proof}
		Note that $\Z[z]$ is a free $\Z[w]$-module with basis $1,z,\dots,z^{m-1}$, so the morphism $m$ is finite, flat and of finite presentation. Since $m$ is closed and dominant, it is surjective. All these properties are stable under base change, so they are also satisfied by $p$.
		
		Now, suppose that $m$ is invertible in $\O(X)$, and we proceed to prove the last claim. For this, we may assume that $X$ is affine. Therefore, we need to show that for every commutative ring $A$ in which $m$ is invertible, and for every $f \in A$, the $A$-algebra
		\[
		\left(\frac{A[z]}{\langle z^m-f \rangle}\right)_z
		\]
		is étale. Indeed, this follows from \cite[Proposition 18.38]{GWII}.
	\end{proof}
	
	Given a commutative ring $R$, we will denote by $\mu_m(R)$ the set of $m$-th roots of unity that are in $R$, i.e.
	\[\mu_m(R) = \left\{\zeta \in R \ \middle| \ \zeta^m = 1 \right\}.\]
	The scheme $X_{f,m}$ comes with a natural $\mu_m(\O(X))$-action by $X$-automorphisms. More precisely, given $\zeta \in \mu_m(\O(X))$, the $X$-automorphism $\zeta: X_{f,m} \to X_{f,m}$ is the pullback of the $\A^1_{\O(X),w}$-morphism
	\[\A^1_{\O(X),z} = \Spec \O(X)[z] \longrightarrow \Spec \O(X)[z] = \A^1_{\O(X),z}\]
	induced by the $\O(X)$-algebra homomorphism
	\[\O(X)[z] \longrightarrow \O(X)[z], \quad z \longmapsto \zeta z.\]
	
	\begin{proposition} \label{quotient}
		Let $R$ be a subring of $\O(X)$ which is an integral domain such that $m$ is invertible in $R$ and $R$ contains all $m$-th roots of unity. Suppose at least one of the following conditions is satisfied:
		\begin{enumerate}[label=(\roman*)]
			\item $X$ is integral and $R = \O(X)$,
			\item $R$ is a field.
		\end{enumerate}
		Then $(X,p)$ is the quotient of $X_{f,m}$ by $\mu_m(R)$.
	\end{proposition}
	\begin{proof}
		We may assume that $X$ is affine. Therefore, we need to show that if $A$ is a commutative ring, the subring of $\mu_m(R)$-invariants of
		\[
		\frac{A[z]}{\langle z^m-f \rangle}
		\]
		is $A$. The claim follows from the fact that either under (i) or (ii), if $\zeta$ is a primitive $m$-th root of unity, then $1-\zeta^i$ is a nonzero divisor of $A$ for every $i=0,\dots,m-1$.
	\end{proof}
	%If $\mu_m(\O(X))$ is finite, and for every $0 < i < m$ there exists $\zeta \in \O(X)$ such that $1-\zeta^i$ is a regular element of $\O_X$ (e.g. if $\O(X)$ contains a field whose characteristic does not divide $m$ and which contains all $m$-th roots of unity, or if $\O(X)$ is integral, its characteristic does not divide $m$ and contains all $m$-th roots of unity), then the pair $(X,p)$ is the quotient of $X_{f,m}$ by $\mu_m(\O(X))$.
	
	We now study the basic properties of $X_{f,m}$.
	
	\begin{proposition} \label{reduced}
		Suppose the following conditions are satisfied:
		\begin{enumerate}[label=(\roman*)]
			\item $X$ is reduced,
			\item $V(f)$ does not contain any irreducible component of $X$,
			\item the characteristic of the residue field of $X$ at every maximal point does not divide $m$.
		\end{enumerate}
		Then $X_{f,m}$ is reduced.
	\end{proposition}
	\begin{proof}
		Being the assertion local, we may assume that $X$ is affine. Therefore, we need to show that if $A$ is a commutative ring and $f \in A$ such that
		\begin{enumerate}[label=(\roman*)]
			\item $A$ is reduced,
			\item $f$ is not contained in any minimal prime of $A$,
			\item for every minimal prime ideal $\p$ of $A$, the characteristic of $A_{\p}$ does not divide $m$,
		\end{enumerate}
		then the ring
		\[
		\frac{A[z]}{\langle z^m-f \rangle}
		\]
		is reduced.
		
		Note that the fact that $A$ is reduced implies that for every minimal prime $\p$ of $A$, the local ring $A_\p$ is a field, and that the natural homomorphism
		\[
		A \longrightarrow \prod_{{\substack{\p \text{ minimal} \\ {\text{prime}}}}} A_\p
		\]
		is injective. Hence the natural homomorphism
		\[
		\frac{A[z]}{\langle z^m-f \rangle} \longrightarrow \prod_{{\substack{\p \text{ minimal} \\ {\text{prime}}}}} \frac{A_\p[z]}{\langle z^m-f \rangle}
		\]
		is also injective,
		%In case the ask for a proof of this fact: Take a the hom. A[z] \to B. Clearly, z_i^m-f_i is in the kernel. Conversely, take a polynomial g(z) in the kernel, and write it as g(z) = (z_1^m-f_1)a_1(z)+...+(z_r^m-f_r)a_r(z)+R(z), where the monimial appearing in R(z) are of the form z_1^{a_1}...z_r^{a_r}, with 0 \leq a_i < m. Hence, por each \p, the image of R(z) an A_\p-linear combination of the z_i^m-f_i. Buy the choice of R(z), this image is zero. By the injectivity of the previous map, R(z) is the zero polynomial.
		and therefore it only remains to show that for every minimal prime $\p$ of $A$, the ring
		\[
		\frac{A_\p[z]}{\langle z^m-f \rangle}
		\]
		is reduced. Indeed, this follows from the fact that $f \neq 0$ in $A_\p$ and that the characteristic of $A_\p$ does not divide $m$.
	\end{proof}
	
	When $X$ is locally noetherian, we will call a point of $X$ \emph{singular} if it is not regular. The set of the singular points of $X$ will be denoted by $X_\sing$.
	
	\begin{proposition} \label{singularities}
		Suppose $X$ is locally noetherian. %Then so is $X_{f,m}$.
		If $m=1$, the set of singular points of $X_{f,1}$ is $p^{-1}(X_\sing)$. If $m > 1$ and invertible in $\O(X)$, and $f$ is invertible as a meromorphic function on $X$, the set of singular points of $X_{f,m}$ is $p^{-1}\big(X_\sing \cup V(f)_\sing\big)$.
	\end{proposition}
	\begin{proof}
		Note that the cover $X_{f,m}$ is locally noetherian by Proposition \ref{projection}. If $m=1$, the projection $p: X_{f,1} \to X$ is an isomorphism and the claim is clear. We therefore treat the $m > 1$ case.
		
		Let $y \in X_{f,m}$ and $x = p(y)$. If $y \not \in V(z)$, then Proposition \ref{projection} implies that $y$ is regular if and only if so is $x$. From now on we suppose that $y \in V(z)$. Being the assertion local, we may assume that $X$ is affine, i.e. $X = \Spec A$ and $X_{f,m} = \Spec B$, where $B = A[z]/\langle z^m-f \rangle$. Similarly, $x = \p$ and $y = \qb = \q/\langle z^m-f \rangle$ for some prime ideal $\q$ of $A[z]$ containing $z^m-f$ such that $\q \cap A = \p$. Note that the fact that $y \in V(z)$ implies that $f \in \p$ and $\q = \langle \p,z \rangle$.
		
		On one hand, we have that $\q/\q^2$ and $\p/\p^2 \oplus A/\p$ are isomorphic as $A/\p$-modules, so we obtain that
		\[\dim_{K(A/\p)} \left((K(A/\p) \otimes_{A/\p} \q/\q^2 \right)= \dim_{K(A/\p)} \left(K(A/\p) \otimes_{A/\p} \p/\p^2\right)+1 = \edim A_\p +1.\]
		On the other hand, as $m > 1$, the kernel of the surjective $A/\p$-module homomorphism $\q/\q^2 \to \qb/\qb^2$ is $\langle f+\q^2 \rangle$, so we deduce that
		\begin{align*}
			\edim B_{\qb} & = \dim_{K(A/\p)} \left(K(A/\p) \otimes_{A/\p} \qb/\qb^2  \right)= \\
			& = \begin{cases}
				\dim_{K(A/\p)}\left(K(A/\p) \otimes_{A/\p} \q/\q^2\right), & \text{ if } f \in \p^2 \\
				\dim_{K(A/\p)}\left(K(A/\p) \otimes_{A/\p} \q/\q^2\right)-1, & \text{ if } f \not \in \p^2
			\end{cases}.
		\end{align*}
		Altogether, we conclude that
		\[\edim B_{\qb} = \begin{cases}
			\edim A_\p+1, & \text{ if } f \in \p^2 \\
			\edim A_\p, & \text{ if } f \not \in \p^2
		\end{cases}.\]
		By Proposition \ref{projection}, the homomorphism $A_\p \to B_{\qb}$ is flat, and hence $\dim A_\p = \dim B_{\qb}$. We conclude that $B_{\qb}$ is regular if and only if $A_\p$ is regular and $f \not \in \p^2$. Since $f_\p \in A_\p$ is a nonzero divisor, this is equivalent to $A/\langle f \rangle$ being regular at the prime $\p/\langle f \rangle$.
	\end{proof}

	In general, the scheme $X_{f,m}$ may not be irreducible even if $X$ is. However, we do have the following sufficient condition:
	
	\begin{corollary} \label{Xfm-irreducible}
		Suppose the following conditions are satisfied:
		\begin{enumerate}[label=(\roman*)]
			\item $X$ is irreducible,
			\item $V(f)$ is nonempty and reduced,
			\item $f$ is invertible as a meromorphic function on $X$,
			\item $m$ is invertible in $\O(X)$,
			\item $\O(X_\red)$ contains all $m$-th roots of unity.
		\end{enumerate}
		Then $X_{f,m}$ is irreducible.
	\end{corollary}
	\begin{proof}
		If $m=1$, the projection $p: X_{f,1} \to X$ is an isomorphism and in particular $X$ is irreducible. We therefore treat the $m > 1$ case. Moreover, after replacing $X$ by its reduction, we assume without loss of generality that $X$ is integral.
		
		By contradiction, suppose that $X_{f,m}$ is not irreducible, and let $C$ and $C'$ be two irreducible components. By Proposition \ref{projection}, the morphism $p: X_{f,m} \to X$ is flat and closed, so \cite[Lemma 14.9]{GWI} implies that $p(C) = X = p(C')$. By Proposition \ref{quotient}, there exists $\zeta \in \mu_m(\O(X))$ such that $\zeta \cdot C = C'$. Since the points in $V(z)$ are invariant under the action of $\mu_m(\O(X))$, we conclude that $V(z)$ is contained in every irreducible component of $X_{f,m}$. In particular, as $X_{f,m}$ is not irreducible, the points of $V(z)$ are not regular. By Proposition \ref{singularities}, we have that $p(V(z))$ is contained in $V(f)_\sing$, and hence $V(f) = V(f)_\sing$. However, this contradicts the fact that $V(f)$ is nonempty and reduced.
	\end{proof}
	
%	\begin{corollary} \label{Xfm-irreducible}
%		Suppose the following conditions are satisfied:
%		\begin{enumerate}[label=(\roman*)]
%			\item $X$ is irreducible,
%			\item $V(f)$ is nonempty and geometrically reduced over $k$,
%			\item the characteristic of $k$ does not divide $m$,
%			\item $k$ contains all $m$-th roots of unity.
%		\end{enumerate}
%		Then $X_{f,m}$ is irreducible.
%	\end{corollary}
%	\begin{proof}
%		If $m=1$, then $X_{1,f}$ is isomorphic to $X$ and irreducible in particular. From now on, we assume that $m > 1$.
%		
%		By contradiction, suppose that $X_{f,m}$ is not irreducible, and let $C$ and $C'$ be two irreducible components. By Proposition \ref{projection}, the morphism $p: X_{f,m} \to X$ is flat and closed, so \cite[Lemma 14.9]{GWI} implies that $p(C) = X = p(C')$. By Proposition \ref{quotient}, there exists $\zeta \in \mu_m(k)$ such that $\zeta \cdot C = C'$. Since the points in $V(z)$ are invariant by the action of $\mu_m(k)$, we conclude that $V(z)$ is contained in every irreducible component of $X_{f,m}$. In particular, since $X_{f,m}$ is not irreducible, the points of $V(z)$ are not smooth. By Proposition \ref{singularities}, we have that $V(z) = p^{-1}(V(f))$ is contained in $(X_{f,m})_\sing = p^{-1}(X_\sing \cup V(f)_\sing)$. % = p^{-1}((X_\sing -V(f) )\cup V(f)_\sing)$.
%		Since $p$ is surjective, we conclude that $V(f)_\sing = V(f)$. However, \cite[Theorem 6.19 and Remark 6.20]{GWI} implies that $V(f)$ is not geometrically reduced.
%	\end{proof}
	
	\begin{remark}
		\begin{enumerate}
			\item More generally (see for instance \cite[\S 3]{Ambro16} or \cite[\S 2.3]{Kollar13}), given a line bundle $\L$ on $X$ and a section $s \in \Gamma(X,\L^{\otimes m})$, there exists a scheme $X_{s,m}$, a morphism $p: X_{s,m} \to X$, and a section $t \in \Gamma(X_{s,m},p^\ast\L)$ such that $p^\ast s = t^{\otimes m}$. Moreover, the tuple $(X_{s,m},p,t)$ is universal with respect to this property. In particular, if we take $\L = \O_X$ and $s=f$, we obtain the cover $X_{f,m}$. We will not need this level of generality for our results.
			\item Let $D$ be an effective Cartier divisor on $X$. Our construction does not globalize to obtain a scheme $X_{D,m}$, a morphism $p: X_{D,m} \to X$, and an effective Cartier divisor $E$ on $X_{D,m}$ such that $p^\ast D = mE$. However, this can be carried out stack-theoretically, see \cite[App. B.2]{AGV08} or \cite[Definition 2.3]{Cadman07}.
		\end{enumerate}
	\end{remark}
	
	\subsection{Normalization}
	
	We now assume that $X$ is locally noetherian and normal. The cover $X_{f,m}$ may not be normal, and we study its normalization $n: X_{f,m}^\norm \to X_{f,m}$. We will denote the composition $p \circ n$ by $q$.%, or by $q^m$ if the integer $m$ is not clear.
	
	The next result by Ambro will be used frequently:
	
	\begin{lemma}[{\cite[Lemma 3.13]{Ambro16}}] \label{ambro}
		Let $A$ be an integrally closed noetherian domain with field of fractions $K$. Suppose that $m$ is invertible in $A$, and that $A$ contains all $m$-th roots of unity. Let $g_1,\dots,g_s \in A$ be prime elements, not pairwise associated, $u \in A$ a unit, and $v_1,\dots,v_s \in \N$. Write $f \coloneqq ug_1^{v_1} \dots g_s^{v_s}$. Then the integral closure $\An$ of $A$ in $K[z]/\langle z^m-f \rangle$ is a free $A$-module with basis
		\[\left\{g_1^{-\left \lfloor \frac{v_1}{m}i \right \rfloor}\dots g_s^{-\left \lfloor \frac{v_s}{m}i \right \rfloor}z^i\right\}_{i=0}^{m-1}.\]
		%Here, $g^{-\left \lfloor \frac{v}{m}i \right \rfloor}$ is an abbreviation for $g_1^{-\left \lfloor \frac{v_1}{m}i \right \rfloor}\dots g_s^{-\left \lfloor \frac{v_s}{m}i \right \rfloor}$.
	\end{lemma}
	
	The following is an application of Lemma \ref{ambro}, which allows us to compute the normalization of $X_{f,m}$ explicitly in codimension one:
	
	\begin{proposition}[{\cite[Lemma 4.4]{Ambro16}}] \label{codim-1}
		Let $A$ be an integrally closed noetherian domain with field of fractions $K$. Suppose that $m$ is invertible in $A$, and that $A$ contains all $m$-th roots of unity. Let $g \in A$ be a prime element, $u \in A$ a unit, and $v \in \N$. Write $f \coloneqq ug^v$, and denote by $\An$ the integral closure of $A$ in $K[z]/\langle z^m-f \rangle$. Denote by $\gcd$ the greatest common divisor of $v$ and $m$, and write $v' = v/\gcd$ and $m' = m/\gcd$. Let $a,b \in \Z$ such that $va+mb = \gcd$ and $0 \leq a < m'$. Then the elements $g^{-v'}z^{m'}$ and $g^bz^a$ are in $\An$, and the $A$-algebra homomorphism
		\[A[r,s] \longrightarrow \An; \quad r \longmapsto g^{-v'}z^{m'}, \  \ s \longmapsto g^bz^a\]
		is surjective with kernel $\langle r^{\gcd}-u, s^{m'}-gr^a \rangle$.
	\end{proposition}
	\begin{proof}
		Note that
		\begin{align*}
			& \left(g^{-v'}z^{m'}\right)^{\gcd} = g^{-v'\gcd}z^{m'\gcd} = g^{-v}z^m = g^{-v}f = u, \\
			& \left(g^bz^a\right)^{m'} - g\left(g^{-v'}z^{m'}\right)^a = g^{m'b}z^{m'a}-g^{1-v'a}z^{m'a} = g^{m'b}z^{m'a}-g^{m'b}z^{m'a} = 0,
		\end{align*}
		which shows that $g^{-v'}z^{m'}$ and $g^bz^a$ are in $\An$ and that the kernel of the map contains $\langle r^{\gcd}-u, s^{m'}-gr^a \rangle$. An easy computation shows that indeed we have equality.
		
		For surjectivity, recall that $\left\{g^{-\left \lfloor \frac{v}{m}i \right \rfloor} z^i\right\}_{i=0}^{m-1}$ is an $A$-basis for $\An$ by Lemma \ref{ambro}. Fix one such $i=0,\dots,m-1$. There exist $\alpha \in \Z$ such that $0 \leq \alpha < m'$ and $a\alpha \equiv i \mod m'$, there exist $\beta \in \Z$ such that $0 \leq \beta < \gcd$ and $\frac{i-a\alpha}{m'} \equiv \beta \mod \gcd$, and there exist $\gamma \in \Z$ such that $a \alpha +m'\beta+m \gamma = i$. We have that
		\begin{align*}
			\frac{v}{m}i & = \frac{v}{m}(a \alpha +m'\beta+m \gamma) = \frac{va\alpha}{m}+v'\beta+v\gamma = \frac{(\gcd-mb)\alpha}{m}+v'\beta+v\gamma = \\
			& = -b\alpha+v'\beta+v\gamma+\frac{\alpha}{m'}.
		\end{align*}
		The particular choice for $\alpha$ implies that
		\[\left\lfloor \frac{v}{m}i \right\rfloor = -b\alpha+v'\beta+v\gamma,\]
		and hence
		\begin{align*}
			g^{-\left \lfloor \frac{v}{m}i \right \rfloor} z^i & = g^{b\alpha-v'\beta-v\gamma} z^{a \alpha +m'\beta+m \gamma} = \left(g^bz^a\right)^\alpha \left(g^{-v'}z^{m'}\right)^\beta (g^{-v}z^m)^\gamma = \\
			& = \left(g^bz^a\right)^\alpha \left(g^{-v'}z^{m'}\right)^\beta (g^{-v}f)^\gamma = u^\gamma \left(g^{-v'}z^{m'}\right)^\beta\left(g^bz^a\right)^\alpha.
		\end{align*}
	\end{proof}
	
	\begin{proposition}[{\cite[Lemma 4.5]{Ambro16}}] \label{vz}
		Suppose that $m$ is invertible in $\O(X)$, and that $\O(X)$ contains all $m$-th roots of unity. Let $\overline{E}$ be a prime divisor on $X_{f,m}^\norm$ and let $E \coloneqq q(\overline{E})$. We will denote by $v_E$ and $v_{\overline{E}}$ the divisorial valuations induced by $E$ and $\overline{E}$ on $X$ and $X_{f,m}^{\norm}$, respectively. Then:
		\begin{enumerate}
			\item The ramification index of $q$ at $\Ebb$ is
			\[\frac{m}{\gcd\{v_E(f),m\}}.\]
			\item The valuation of $n^\flat(z)$ with respect to $v_{\Ebb}$ is
			\[\frac{v_E(f)}{\gcd\{v_E(f),m\}}.\]
		\end{enumerate}
	\end{proposition}
	\begin{proof}
		As $X$ is normal, it is regular in codimension one, so there exists an open affine integral subscheme $U = \Spec A$ of $X$ meeting $E$ such that $f|_U = ug^{v_E(f)}$ for some $u \in A^\times$ and $g \in A$ such that $E \cap U = V(g)$. By Proposition \ref{codim-1}, if we denote by $\gcd$ the greatest common divisor of $v_E(f)$ and $m$ and write $m' = m/\gcd$, we know that
		\[q^{-1}(U) = \Spec \frac{A[r,s]}{\langle r^{\gcd}-u, s^{m'}-r^ag \rangle}\]
		for some $a \in \N$. This shows that $q^{-1}(U)$ and $(U_{u,\gcd})_{r^ag,m'}$ are $U$-isomorphic. The morphism $(U_{u,\gcd})_{r^ag,m'} \to U$ is the composition of $(U_{u,\gcd})_{r^ag,m'} \to U_{u,\gcd}$ and $U_{u,\gcd} \to U$. The former has ramification index $m'$ at $\Ebb$, and the latter is étale by Proposition \ref{projection}. This shows (1).
		
		To show (2), note that $v_{\overline{E}}(n^\flat p^\flat(g)) = m'$, and hence,
		\begin{align*}
			mv_{\overline{E}}(n^\flat(z)) & = v_{\overline{E}}(n^\flat(z^m)) =  v_{\overline{E}}(n^\flat p^\flat(f)) = v_{\overline{E}}(n^\flat p^\flat(ug^{v_E(f)})) = v_E(f)v_{\overline{E}}(n^\flat p^\flat(g)) = \\
			& = v_E(f)m'.
		\end{align*}
		Thus, we conclude that
		\[v_{\overline{E}}(n^\flat(z)) = \frac{v_E(f)m'}{m} = \frac{v_E(f)}{\gcd\{v_E(f),m\}}.\]
	\end{proof}

%	Now let $k$ be a field, and assume that $X$ is endowed with a locally of finite type $k$-scheme structure. In the optimal case, the normalization smoothes most of the points:
%	
%	\begin{corollary} \label{normalization-singularities}
%		Assume that $X$ smooth over $k$ and that $f$ defines a snc divisor. Suppose that the characteristic of $k$ does not divide $m$ and that $k$ contains all $m$-th roots of unity. For every $E \in \CC$, the normalization $X_{f,m}^{\norm}$ is smooth over $k$ at every point in $q^{-1}(E^\circ)$.
%	\end{corollary}
%	\begin{proof}
%		Every point of $E^\circ$ lies in an open affine neighborhood $U = \Spec A$ such that $f|_U = ug^{v_E(f)}$ for some $u \in A^\times$ and $g \in A$ such that $E \cap U = V(g)$. Denote by $\gcd$ the gratest common divisor of $v_E(f)$ and $m$. By Proposition \ref{codim-1}, there exists $a \in \N$ such that $q^{-1}(U) = (U_{u,\gcd})_{r^ag,m'}$, where $r$ is the canonical function on $U_{u,\gcd}$. Now the claim follows from Proposition \ref{singularities}.
%	\end{proof}
%	
%	Despite Corollary \ref{normalization-singularities}, the normalization $X_{f,m}^{\norm}$ will not be regular in general. In the next sections, we explain how to solve its singularities combinatorially.
	
	\subsection{The Denef-Loeser covers and the Mumford space}
	
	We now assume that $X$ is regular, and that $f$ defines a snc divisor on $X$. %We implicitly assume that $f$ is invertible in the sheaf of meromorphic functions of $X$, i.e. that f_x is regular in \O_x for every $x \in X
	Restricting to its connected components, we may furthermore assume that $X$ is integral. We will simply write $\mu_m$ for $\mu_m(\O(X))$.
	
	Denote by $\CC$ the set of irreducible components of $V(f)$. For each $\E \subseteq \CC$, denote
	\[
	\E^\circ = \bigcap \E - \bigcup (\CC-\E)
	\]
	and
	\[v_\E(f) = \gcd\{v_E(f) \ | \ E \in \CC\}.\]
	
	Note that $\E^\circ$ becomes a regular scheme when endowed with the reduced subscheme structure, and that the set of connected components of the subsets $\E^\circ$ is a stratification of $X$. When $\E = \{E\}$, we will simply write $E^\circ$ for $\{E\}^\circ$.
	
	In \cite{DL98}, Denef and Loeser introduce a cover $\widetilde{\E}^\circ \to \E^\circ$ for each $\E \subseteq \CC$, which will be referred to as the \emph{Denef-Loeser cover} of $\E$. The construction is as follows. Every point in $\E^\circ$ lies in an open subscheme $U$ such that $f|_U = ug^{v_\E(f)}$ for some $u \in \O(U)^\times$ and $g \in \O(U)$. Denote by $\widetilde{\E}^\circ_U \to \E^\circ \cap U$ the restriction of $U_{u,v_\E(f)} \to U$ over $\E^\circ \cap U$. All these morphisms glue together to obtain a well-defined morphism $\widetilde{\E}^\circ \to \E^\circ$. By Proposition \ref{projection}, this morphism is finite, faithfully flat and of finite presentation. If in addition $v_\E(f)$ is invertible in $\O(X)$, then it is also étale. Note that $\widetilde{\E}^\circ$ comes with a natural $\mu_{v_\E(f)}$-action compatible with the Denef-Loeser cover.
	
	Let $\E \subseteq \CC$ and $S$ a connected component of $\E^\circ$. The inverse image of $S$ by the Denef-Loeser cover of $\E$ may not be connected, and we will denote by $n_S$ the number of its connected components. Note for the moment that $n_S$ divides $v_\E(f)$, %It follows from the fact that $\mu_{v_\E(f)}$ acts transitively on $\E^\circ$.
	but in Corollary \ref{ns-div} below we will give stronger divisibility restrictions.
	
	We will now show that $X_{f,m}^{\norm}$ is closely related to the Denef-Loeser covers, cf. \cite[Proposition 2.3.2]{Nicaise13}.
	
	\begin{lemma} \label{normalization-lemma}
		Let $A$ be an integrally closed noetherian domain with field of fractions $K$. Suppose that $m$ is invertible in $A$, and that $A$ contains all $m$-th roots of unity. Let $g _1,\dots,g_s \in A$ be prime elements, not pairwise associated, $u \in A$ a unit, and $v_1,\dots,v_s \in \N$. Write $f \coloneqq ug_1^{v_1}\dots g_s^{v_s}$, and denote by $\An$ the integral closure of $A$ in $K[z]/\langle z^m-f \rangle$. Denote by $\gcd$ the greatest common divisor of $v_1,\dots,v_s$ and $m$, and write $v_l' = v_l/\gcd$ for each $l=1,\dots,s$ and $m' = m/\gcd$. Then the element $g_1^{-v_1'} \dots g_s^{-v_s'}z^{m'}$ is in $\An$, and the $A$-algebra homomorphism
		\begin{equation*}
			A[r] \longrightarrow \frac{\An}{\sqrt{\An g_1+\dots+\An g_s}}, \quad r \longmapsto g_1^{-v_1'} \dots g_s^{-v_s'}z^{m'}
		\end{equation*}
		is surjective with kernel
		\[A[r] \cdot (r^{\gcd}-u) + A[r] \cdot \sqrt{Ag_1+\dots+Ag_s}.\]
		%Suppose that $X$ is locally noetherian, connected and normal, that $m$ is invertible in $\O(X)$, and that $\O(X)$ contains all $m$-th roots of unity. Suppose also that $f=ug_1^{v_1} \dots g_s^{v_s}$, where $u \in \O(X)^\times$ and $g_1,\dots,g_s \in \O(X)$ are such that the $V(g_i)$ are different prime divisors. Denote by $\gcd$ the greatest common divisor of $v_1,\dots,v_s$ and $m$. Consider the projections $p: X_{f,m} \to X$ and $\pi: X_{u,\gcd} \to X$, and the normalization $n: X^\norm_{f,m} \to X_{f,m}$. Then $n^{-1}p^{-1}(V(g_1,\dots,g_s))_\red$ and $\pi^{-1}(V(g_1,\dots,g_s))_\red$ are isomorphic over $V(g_1,\dots,g_s)$.
	\end{lemma}
	\begin{proof}
		For the sake of notation, we will use $g^{-v'}$ and $g^{-\left \lfloor \frac{v}{m}i \right \rfloor}$ as abbreviations for
		\[g_1^{-v_1'} \dots g_s^{-v_s'} \ \ \text{ and } \ \ g_1^{-\left \lfloor \frac{v_1}{m}i \right \rfloor}\dots g_s^{-\left \lfloor \frac{v_s}{m}i \right \rfloor},\]
		respectively. Recall that by Lemma \ref{ambro},
		\[\left\{g^{-\left \lfloor \frac{v}{m}i \right \rfloor} z^i\right\}_{i=0}^{m-1}\]
		is an $A$-basis for $\An$. For every $i \in \Z$, we have that
		\begin{align} \label{integral}
			\left(g^{-\left \lfloor \frac{v}{m}i \right \rfloor} z^i \right)^{m/\gcd\{i,m\}} & = g^{-\frac{m}{\gcd\{i,m\}}\left \lfloor \frac{v}{m}i \right \rfloor}\left(z^m \right)^{i/\gcd\{i,m\}} = \notag \\
			& = g^{-\frac{m}{\gcd\{i,m\}}\left \lfloor \frac{v}{m}i \right \rfloor}\left(ug^v \right)^{i/\gcd\{i,m\}} = \notag \\
			& = u^{i/\gcd\{i,m\}}g^{\frac{1}{\gcd\{i,m\}}\left(vi-m\left \lfloor \frac{v}{m}i \right \rfloor \right)}.
		\end{align}
		In the particular case of $i=m'$, we obtain that $g^{v'}z^{m'}$ is a root of $r^{\gcd}-u$, which shows that $g^{v'}z^{m'}$ is in $\An$.
		
		Let $i \in \Z$. If $m'$ does not divide $i$, then $m/\gcd\{v_l,m\}$ does not divide $i$ for some $l = 1,\dots,s$, i.e. $v_li-m\left \lfloor \frac{v_l}{m}i \right \rfloor > 0$. Therefore, by \eqref{integral}, $g^{-\left \lfloor \frac{v}{m}i \right \rfloor} z^i$ is contained in $\sqrt{\An g_1+\dots+\An g_s}$.
		
		On the other hand, if $m'$ divides $i$, then 
		\[g^{-\left \lfloor \frac{v}{m}i \right \rfloor} z^i = \left(g^{-v'}z^{m'}\right)^{i/m'}.\]
		This shows surjectivity.
		
		For the kernel, note that $\sqrt{Ag_1+\dots+Ag_s}$ is contained in it, and we have already argued that so is $r^{\gcd}-u$. Conversely, let $a_0,\dots,a_{\gcd-1} \in A$ such that
		\begin{equation} \label{eq}
			a_0+a_1\left(g^{-v'}z^{m'}\right)+\dots+a_{\gcd-1}\left(g^{-v'}z^{m'}\right)^{\gcd-1} \in \sqrt{\An g_1+\dots+\An g_s},
		\end{equation}
		and we wish to show that $a_0,\dots,a_{\gcd-1}$ are all in $\sqrt{Ag_1+\dots+Ag_s}$.
		
		Let $\zeta$ be a primitive $m$-th root of unity. We apply the action of $\zeta$ to \eqref{eq}, and get
		\begin{equation*} %\label{eq2}
			a_0+a_1\zeta^{m'}\left(g^{-v'}z^{m'}\right)+\dots+a_{\gcd-1}\zeta^{m'(\gcd-1)}\left(g^{-v'}z^{m'}\right)^{\gcd-1} \in \sqrt{\An g_1+\dots+\An g_s}.
		\end{equation*}
		Subtracting this equation to \eqref{eq}, and using the fact that $g^{-v'}z^{m'}$ is a unit, we get
		\[a_1\left(1-\zeta^{m'}\right)+\dots+a_{\gcd-1}\left(1-\zeta^{m'(\gcd-1)}\right)\left(g^{-v'}z^{m'}\right)^{\gcd-2} \in \sqrt{\An g_1+\dots+\An g_s}.\]
		Arguing repeatedly, we arrive at
		\[a_{\gcd-1}\left(1-\zeta^{m'}\right) \dots \left(1-\zeta^{m'(\gcd-1)}\right) \in \sqrt{\An g_1+\dots+\An g_s}.\]
		Note that $\zeta^{m'}$ is a primitive $\gcd$-th root of unity. Since $\gcd$ is invertible in $A$, we have that $1-\zeta^{m'i}$ is invertible in $A$ for every $i=1,\dots,\gcd-1$. Therefore, $a_{\gcd-1}$ is in $\sqrt{\An g_1+\dots+\An g_s}$, and \eqref{eq} becomes
		\[a_0+a_1\left(g^{-v'}z^{m'}\right)+\dots+a_{\gcd-2}\left(g^{-v'}z^{m'}\right)^{\gcd-2} \in \sqrt{\An g_1+\dots+\An g_s}.\]
		Arguing inductively, we conclude that $a_0,\dots,a_{\gcd-1}$ are all contained in
		\[A \cap \sqrt{\An g_1+\dots+\An g_s} = \sqrt{Ag_1+\dots+Ag_s}.\]
	\end{proof}
	
	\begin{proposition} \label{covers-normalization}
		Suppose that $m$ is invertible in $\O(X)$, and that $\O(X)$ contains all $m$-th roots of unity. %Consider the normalization $n: X^\norm_{f,m} \to X_{f,m}$.
		Then $q^{-1}(\E^\circ)_\red$ and the quotient of $\widetilde{\E}^\circ$ by $\mu_{v_\E(f)/\gcd\{v_\E(f),m\}}$ are canonically isomorphic over $\E^\circ$.
	\end{proposition}
	\begin{proof}
		It is an immediate consequence of Lemma \ref{normalization-lemma}.
	\end{proof}
	
	\begin{corollary} \label{ns-m}
		Suppose that $m$ is invertible in $\O(X)$, and that $\O(X)$ contains all $m$-th roots of unity. Let $S$ be a stratum. The number of connected components of $q^{-1}(S)$ is $\gcd\{n_S,m\}$.
	\end{corollary}
%	\begin{proof}
%		It follows from the fact that $\mu_{v_\E(f)}$ acts transitively on $\E^\circ$.
%	\end{proof}
	
	Proposition \ref{covers-normalization} also shows that the Denef-Loeser covers come with more structure; namely, adjacency relations between connected components of different covers. Indeed, we consider the following construction, which was first used by Mumford in \cite[Ch. 2 \S 3]{KKMSD73}:
	
	\begin{definition} \label{Mumford}
		Assume that for every $E \in \CC$, the valuation $v_E(f)$ is invertible in $\O(X)$ and that $\O(X)$ contains all $v_E(f)$-th roots of unity. Denote by $\ell$ the least common multiple of $\{v_E(f)\}_{E \in \CC}$. We will call $\Xt \coloneqq X_{f,\ell}^{\norm}$ the \textbf{Mumford space} of $(X,f)$. It comes with a natural finite morphism $\varphi: \Xt \to X$, a function $\ft \in \O(\Xt)$, and a $\mu_\ell$-action.
	\end{definition}
	
	The Mumford space is an algebraic analogue of the A'Campo space, see \cite[\S2]{ACampo75}. By Proposition \ref{covers-normalization}, $\Xt$ can be seen as a disjoint union of the Denef-Loeser covers. Therefore, given $\E, \E' \subseteq \CC$ and two connected components $\widetilde{S}$ and $\widetilde{S}'$ of $\widetilde{\E}^\circ$ and $\widetilde{\E}'^\circ$, we may consider whether $\widetilde{S}$ is contained in the closure of $\widetilde{S}'$ as subsets of $\Xt$. This extra data will be important to describe the desingularization of $X_{f,m}^{\norm}$ in the next section.
	
	If $M$ is a positive multiple of $m$, we will denote by $q^M_m: X_{f,M}^{\norm} \to X_{f,m}^{\norm}$ the natural morphism. We will simply write $q^M$ for $q^M_1$.%Note that $q^M_m$ is compatible with the $\mu_{M/m}$-action of $X_{f,M}^{\norm}$.
	
	\begin{lemma} \label{quotient2}
		Let $M$ be a positive multiple of $m$, and suppose that $M/m$ is invertible in $\O(X)$ and that $\O(X)$ contains all $(M/m)$-th roots of unity. Then $(X_{f,m}^{\norm},q^M_m)$ is the quotient $X_{f,M}^{\norm}$ by $\mu_{M/m}$.
	\end{lemma}
	\begin{proof}
		It is a consequence of Proposition \ref{quotient} and the fact that quotients are compatible with normalization.
	\end{proof}
	
	\begin{lemma} \label{qm}
		Let $M$ be a positive multiple of $m$, and suppose that $M$ is invertible in $\O(X)$ and that $\O(X)$ contains all $M$-th roots of unity. Let $S$ be a stratum, and $S_m$ be a connected component of $q^{-1}(S)$.
		\begin{enumerate}
			\item The restriction $q^M_m: (q^M)^{-1}(S) \to q^{-1}(S)$ is étale.
			\item If $S_M$ is a connected component of $(q^M_m)^{-1}(S_m)$, then $q^M_m(S_M) = S_m$.
			\item If $S_M$ is a connected component of $(q^M_m)^{-1}(S_m)$, then $\{\zeta \cdot S_M\}_{\zeta \in \mu_{M/m}}$ is the set of connected components of $(q^M_m)^{-1}(S_m)$.
			\item The subset $(q^M_m)^{-1}(S_m)$ has $\gcd\{n_S,M\}/\gcd\{n_S,m\}$ connected components.
		\end{enumerate}
	\end{lemma}
	\begin{proof}
		(1) By Proposition \ref{covers-normalization}, the restrictions $q: q^{-1}(S) \to S$ and $q^M: (q^M)^{-1}(S) \to S$ are étale, so the claim follows from \cite[Remark 18.36]{GWII}.
		
		(2) It follows from (1) and \cite[Lemma 14.9]{GWI}.
		
		(3) For every $\zeta \in \mu_{M/m}$, we have that $\zeta \cdot (q^M_m)^{-1}(S_m) = (q^M_m)^{-1}(S_m)$, so $\zeta \cdot S_M$ is a connected component of $(q^M_m)^{-1}(S_m)$. Conversely, if $S_M'$ is another connected component of $(q^M_m)^{-1}(S_m)$, by (2) we have that $q^M_m(S_M) = S_m = q^M_m(S_M')$, and by Lemma \ref{quotient2} there exists $\zeta \in \mu_{M/m}$ such that $S_M = \zeta \cdot S_M'$.
		
		(4) Let $S_m'$ be another connected component of $q^{-1}(S)$. Since $q(S_m) = S = q(S_m')$ and $\mu_M^{M/m} = \mu_m$, Lemma \ref{quotient2} implies that there exists $\zeta \in \mu_M$ such that $S_m = \zeta^{M/m} \cdot S_m'$. Thus, $\zeta \cdot (q^M_m)^{-1}(S_m') = (q^M_m)^{-1}(\zeta^{M/m} \cdot S_m') = (q^M_m)^{-1}(S_m)$, and in particular we conclude that $(q^M_m)^{-1}(S_m)$ and $(q^M_m)^{-1}(S_m')$ have the same number of connected components. Now the claim follows from the fact that $q^{-1}(S)$ and $(q^M)^{-1}(S)$ have $\gcd\{n_S,m\}$ and $\gcd\{n_S,M\}$ connected components, respectively.
	\end{proof}
	
	\begin{proposition} \label{adjacencies}
		For every $E \in \CC$, suppose that $v_E(f)$ and $m$ are invertible in $\O(X)$, and that $\O(X)$ contains all $v_E(f)$-th and $m$-th roots of unity. Denote by $M$ the least common multiple of $\{v_E(f)\}_{E \in \CC}$ and $m$. We have the following commutative diagram:
		% https://q.uiver.app/#q=WzAsNCxbMSwwLCJYX3tmLE19XntcXG5vcm19Il0sWzAsMSwiXFxYdCJdLFsyLDEsIlhfe2YsbX1ee1xcbm9ybX0iXSxbMSwyLCJYIl0sWzAsMSwicV5NX1xcZWxsIiwyXSxbMCwyLCJxXk1fbSJdLFsxLDMsIlxcd2lkZXRpbGRle3F9IiwyXSxbMiwzLCJxIl0sWzAsMywicV5NIl1d
		\[\begin{tikzcd}
			& {X_{f,M}^{\norm}} & \\
			\Xt && {X_{f,m}^{\norm}} \\
			& X
			\arrow["{q^M_\ell}"', from=1-2, to=2-1]
			\arrow["{q^M_m}", from=1-2, to=2-3]
			\arrow["{q^M}", from=1-2, to=3-2]
			\arrow["{\varphi}"', from=2-1, to=3-2]
			\arrow["q", from=2-3, to=3-2]
		\end{tikzcd}\]
		\begin{enumerate}
			\item Let $S$ be a stratum, and $\widetilde{S}$ be a connected component of $\varphi^{-1}(S)$. Then $q^M_m((q^M_\ell)^{-1}(\widetilde{S}))$ is a connected component of $q^{-1}(S)$.
			\item Let $S$ be a stratum. Every connected component of $q^{-1}(S)$ is of the form $q^M_m((q^M_\ell)^{-1}(\widetilde{S}))$ for some connected component $\widetilde{S}$ of $\varphi^{-1}(S)$.
			\item Let $S$ and $S'$ be two strata, and let $\widetilde{S}$ and $\widetilde{S}'$ be connected components of $\varphi^{-1}(S)$ and $\varphi^{-1}(S')$, respectively. Then $q^M_m((q^M_\ell)^{-1}(\widetilde{S})) = q^M_m((q^M_\ell)^{-1}(\widetilde{S}'))$ if and only if $\widetilde{S} = \zeta \cdot \widetilde{S'}$ for some $\zeta \in \mu_{\ell/\gcd\{\ell,m\}}$.
			\item Let $S$ and $S'$ be two strata, and let $\widetilde{S}$ and $\widetilde{S}'$ be connected components of $\varphi^{-1}(S)$ and $\varphi^{-1}(S')$, respectively. Then $q^M_m((q^M_\ell)^{-1}(\widetilde{S}))$ is contained in the closure of $q^M_m((q^M_\ell)^{-1}(\widetilde{S}'))$ if and only if $\widetilde{S}$ is contained in the closure of $\zeta \cdot \widetilde{S'}$ for some $\zeta \in \mu_{\ell/\gcd\{\ell,m\}}$.
		\end{enumerate}
	\end{proposition}
	\begin{proof}
		(1) As $n_S$ divides $\ell$, Lemma \ref{qm}(4) implies that $(q^M_\ell)^{-1}(\widetilde{S})$ is connected. By Lemma \ref{qm}(2), $q^M_m((q^M_\ell)^{-1}(\widetilde{S}))$ is a connected component of $q^{-1}(S)$.
		
		(2) Let $S_m$ be a connected component of $q^{-1}(S)$. Let $S_M$ be a connected component of $(q^M_m)^{-1}(S_m)$, and denote $\widetilde{S} = q^M_\ell(S_M)$. By Lemma \ref{qm}(2), $\widetilde{S}$ is a connected component of $\varphi^{-1}(S)$. Now
		\[q^M_m\big((q^M_\ell)^{-1}(\widetilde{S})\big) = q^M_m\big((q^M_\ell)^{-1}(q^M_\ell(S_M))\big) = q^M_m\left(\bigcup_{\zeta \in \mu_{M/\ell}} \zeta \cdot S_M\right).\]% = q^M_m(S_M) = S_m\]
		By Lemma \ref{qm}(3), the set $\{\zeta \cdot S_M\}_{\zeta \in \mu_{M/\ell}}$ is the set of connected components of $(q^M_\ell)^{-1}q^M_\ell(S_M)$. However, by Lemma \ref{qm}(4), $(q^M_\ell)^{-1}q^M_\ell(S_M)$ is connected, which implies that $\zeta \cdot S_M = S_M$ for every $\zeta \in \mu_{M/\ell}$. We conclude that
		\[q^M_m((q^M_\ell)^{-1}(\widetilde{S})) = q^M_m(S_M) = S_m,\]
		where the last equality is a consequence of Lemma \ref{qm}(2).
		
		(3) By Lemma \ref{quotient2}, we have that $q^M_m((q^M_\ell)^{-1}(\widetilde{S})) = q^M_m((q^M_\ell)^{-1}(\widetilde{S}'))$ if and only if there exists $\xi \in \mu_{M/m}$ such that $(q^M_\ell)^{-1}(\widetilde{S}) = \xi \cdot (q^M_\ell)^{-1}(\widetilde{S}')$. Note that $\xi \cdot (q^M_\ell)^{-1}(\widetilde{S}') = (q^M_\ell)^{-1}(\xi^{M/\ell} \cdot \widetilde{S}')$, and that $\mu_{M/m}^{M/\ell} = \mu_{\ell/\gcd\{\ell,m\}}$, so the claim follows from the surjectivity of $q^M_\ell$.
		
		(4) We will use bars to denote the closure of a subset. We have that $q^M_m((q^M_\ell)^{-1}(\widetilde{S}))$ is contained in the closure of $q^M_m((q^M_\ell)^{-1}(\widetilde{S}'))$ if and only if $(q^M_\ell)^{-1}(\widetilde{S})$ is contained in
		\[(q^M_m)^{-1}q^M_m\big(\overline{(q^M_\ell)^{-1}(\widetilde{S}')}\big) = \bigcup_{\xi \in \mu_{M/m}} \xi \cdot \overline{(q^M_\ell)^{-1}(\widetilde{S}')} = \bigcup_{\xi \in \mu_{M/m}}  \overline{(q^M_\ell)^{-1}(\xi^{M/\ell} \cdot \widetilde{S}')}.\]
		Hence there exists $\xi \in \mu_{M/m}$ such that $(q^M_\ell)^{-1}(\widetilde{S})$ is contained in $\overline{(q^M_\ell)^{-1}(\xi^{M/\ell} \cdot \widetilde{S}')}$. Using again the fact that $\mu_{M/m}^{M/\ell} = \mu_{\ell/\gcd\{\ell,m\}}$ and the surjectivity of $q^M_\ell$, we conclude the proof.
	\end{proof}
	
	\begin{corollary} \label{ns-div}
		Let $S$ and $S'$ be two strata. If $S$ is contained in the closure of $S'$, then $n_{S'}$ divides $n_S$.
	\end{corollary}
	\begin{proof}
		We claim that every connected component $\widetilde{S}$ of $\varphi^{-1}(S)$ is contained in the closure of a connected component of $\varphi^{-1}(S')$. Indeed, let $\widetilde{S'}$ be a connected component of $\varphi^{-1}(S')$. By Lemma \ref{qm}(2), we have that $\varphi(\widetilde{S}') = S'$, so $\{\zeta \cdot \overline{\widetilde{S}'}\}_{\zeta \in \mu_\ell}$ is the set of connected components of $\varphi^{-1}(\overline{S'})$. Since $\varphi^{-1}(S)$ is contained in $\varphi^{-1}(\overline{S'})$, the claim follows.
		
		Therefore, let $\widetilde{S}$ be a connected component of $\varphi^{-1}(S)$ and $\widetilde{S}'$ a connected component of $\varphi^{-1}(S')$ whose closure contains $\widetilde{S}$. The stabilizer of $\widetilde{S}$ by the action of $\mu_\ell$ in the set of connected components of $\varphi^{-1}(S)$ is $\mu_{\ell/n_S}$. Therefore, $\widetilde{S}$ is also contained in the closure of $\zeta \cdot \widetilde{S}'$ for every $\zeta \in \mu_{\ell/n_S}$. Since the closures of the connected components of $\varphi^{-1}(S')$ are disjoint, we conclude that $\zeta \cdot \widetilde{S}' = \widetilde{S}'$ for every $\zeta \in \mu_{\ell/n_S}$. This implies that $\mu_{\ell/n_S}$ is contained in $\mu_{\ell/n_{S'}}$, and hence $n_{S'}$ divides $n_S$.
	\end{proof}
	
	\subsection{Desingularization via log blow-ups} \label{log blow}
	
	We now assume that $X$ is quasicompact and regular, and that $f$ defines a snc divisor on $X$.
	%In this section we still assume that $X$ is regular, and that $f$ defines a snc divisor on $X$. %We implicitly assume that $f$ is invertible in the sheaf of meromorphic functions of $X$, i.e. that f_x is regular in \O_x for every $x \in X
	Despite these hypotheses, the normalization $X_{f,m}^{\norm}$ may not be regular, but its desingularization can be nicely described using the language of logarithmic geometry.
	
	More precisely, we will regard $X$ as a log scheme with the divisorial log structure induced by $V(f)$. Similarly, for every noetherian ring $R$, we endow $\A^1_R = \Spec R[z]$ with the divisorial log structure induced by $V(z)$. With these new structures both $X$ and $\A^1_R$ are log regular, see \cite[Definition 2.1]{Kato94}.
	
	The morphisms $f: X \to \A^1$ and $m: \A^1_R \to \A^1_R$ can be naturally viewed as morphisms between log schemes. Moreover, in the latter, we have the following:
	
	\begin{lemma} \label{log-etale}
		Let $R$ be a noetherian ring in which $m$ is invertible. Then the morphism $m: \A^1_R \to \A^1_R$ is log étale.
	\end{lemma}
	\begin{proof}
		The morphism $m$ corresponds to the monoid homomorphism $\N \to \N$, $1 \mapsto m$. Its groupification $\Z \to \Z$ is injective, and its cokernel is $\Z/m\Z$. Now the claim follows from \cite[Proposition 3.4]{Kato89}.
	\end{proof}
	
	Note that $X_{f,m}^{\norm}$ is also a log scheme with the divisorial log structure induced by $V(n^\flat(z))$. In fact, it is the fs fiber product of $f: X \to \A^1$ and $m: \A^1 \to \A^1$, see \cite[\S 3.7]{BN20}. Now assume moreover that $m$ is invertible in $\O(X)$. Since log smoothness is preserved under fs base change, Lemma \ref{log-etale} implies that $X_{f,m}^{\norm}$ is log smooth over $X$. In particular, \cite[Theorem 8.2]{Kato94} implies that $X_{f,m}^{\norm}$ is log regular.
	
	Every log regular log scheme admits a fan, see \cite[\S 10]{Kato94}. It is a monoidal space whose underlying topological space is the set of points of the log scheme such that the image of the noninvertible elements of the monoid generates the maximal ideal. Its associated sheaf of monoids is the restriction of the sharpification of the sheaf of monoids of the log scheme. Our goal is to describe the fan of $X_{f,m}^{\norm}$ in terms of the geometry of $X$ and $f$.
	
	Set-theoretically, the fan $F(X_{f,m}^{\norm})$ is the set of the points of $X_{f,m}^{\norm}$ that are mapped by $q$ to a generic point of some subset $\E^\circ$. By Corollary \ref{ns-m}, if $x$ is the generic point of a connected component of $\E^\circ$, then there are $\gcd\{n_S,m\}$ points in $X_{f,m}^{\norm}$ over $x$.
	
	Topologically, $F(X_{f,m}^{\norm})$ can be described in terms of specialization relations, which in turn are completely understood in Proposition \ref{adjacencies} in terms of the Denef-Loeser covers and their adjacency relations encoded in the Mumford space of $(X,f)$.
	
	For every point $\overline{x}$ of $F(X^\norm_{f,m})$ over a point $x$ of $F(X)$, we have that
	\[M_{F(X_{f,m}^\norm),\overline{x}} = \left(M_{F(X),x} \oplus_\N \frac{1}{m}\N\right)^{\sat, \#}.\]
	
	Moreover, if $x$ is in $\E^\circ$, then $M_{F(X),x}$ is isomorphic to $\N^{\E}$, and the monoid homomorphism $\N \to M_{F(X),x}$ corresponds to $\N \to \N^{\E}$, $1 \mapsto (v_E(f))_{E \in \E}$. The groupification of $\N^{\E} \oplus_\N \frac{1}{m}\N$ is isomorphic to the subgroup $\Z^{\E}+\frac{(v_E(f))_E}{m}\Z$ of $\Q^{\E}$, so we conclude that
	\[
	M_{F(X_{f,m}^\norm),\overline{x}} \cong \left(\Z^{\E}+\frac{(v_E(f))_{E \in \E}}{m}\Z\right) \cap \Q_{\geq 0}^{\E}.
	\]
	
	As a byproduct, we also get:
	
	\begin{corollary} \label{normalization-singularities}
		If $\overline{x}$ is a point over a point in $E^\circ$ for some $E \in \CC$, then $X_{f,m}^{\norm}$ is regular at $\overline{x}$.
	\end{corollary}
	\begin{proof}
		The above computation specializes to the following:
		\[
		M_{F(X_{f,m}^\norm),\overline{x}} \cong \left(\Z+\frac{v_E(f)}{m}\Z\right) \cap \Q_{\geq 0} = \frac{v_E(f)}{m}\N \cong \N.
		\]
	\end{proof}
	
	We have completely described the fan of $X_{f,m}^{\norm}$. Therefore, we can apply the desingularization algorithm of log regular schemes \cite[\S 10]{Kato94} or \cite[\S 5]{Niziol06} to obtain a resolution of singularities of $X_{f,m}^{\norm}$.% (cf. \cite[Theorem 11*, \S 2, Ch. 2]{KKMSD73} and \cite[Theorem 11.1.9]{CLS11}).

	\subsection{An embedded resolution of $(X_{f,m},z)$} \label{section-resolution}
	
	We now assume that $X$ is noetherian and reduced.
	
	\begin{definition}
		Let $Y$ be a reduced noetherian scheme and $h: Y \to X$ a birational morphism. If $U$ is the largest open subscheme of $X$ such that $h: h^{-1}(U) \to U$ is an isomorphism, we will call the complement of $h^{-1}(U)$ in $Y$ the \textbf{exceptional locus} of $h$. A prime divisor on $Y$ contained in the exceptional locus of $h$ will be called an \textbf{exceptional divisor} of $h$. We will denote by $\Exc h$ the Weil divisor on $Y$ obtained by summing all exceptional divisors of $h$ with coefficient one.
	\end{definition}
	
	\begin{definition} \label{emb-resolution}
		Let $Z$ be a closed subscheme of $X$ and $\Sigma$ a closed subset of $Z$.
		\begin{enumerate}
			\item A \textbf{resolution} of $X$ is a proper birational morphism $h: Y \to X$ such that $Y$ is regular.
			\item An \textbf{embedded resolution} of $(X,Z,\Sigma)$ is a resolution $h: Y \to X$ of $X$ such that the exceptional locus of $h$ is of pure codimension one, $h^{-1}(Z)$ is an effective Cartier divisor, $\Exc h + h^{-1}(Z)$ is snc, and $h^{-1}(\Sigma)$ is of pure codimension one.
		\end{enumerate}
	\end{definition}
	
	\begin{notation} \label{notation-z-sigma}
		Let $Z$ and $\Sigma$ be as in Definition \ref{emb-resolution}.
		\begin{enumerate}
			\item When $\Sigma = Z$, we will abbreviate the tuple $(X,Z,Z)$ by $(X,Z)$. Similarly, when $Z = V(f)$ for some $f \in \O(X)$, we will write $(X,f,\Sigma)$ for $(X,V(f),\Sigma)$.
			\item Given an embedded resolution $h: Y \to X$ of $(X,Z,\Sigma)$, we will denote by $\CC$ and $\CC_\Sigma$ the set of irreducible components of $h^{-1}(Z)$ and $h^{-1}(\Sigma)$, respectively. Note that $\CC_\Sigma$ is contained in $\CC$.
		\end{enumerate}
	\end{notation}
	
%	\begin{remark}
%		Later on, when $X$ is endowed with a finite type $k$-scheme structure for some field $k$, we will understand that a resolution $h: Y \to X$ of $X$ satisfies $Y$ to be smooth over $k$.
%	\end{remark}
	
	Suppose that for every irreducible component $C$ of $X$ (endowed with the reduced subscheme structure), the characteristic of $\O_{C}(C)$ does not divide $m$ and that $\O_{C}(C)$ contains all $m$-th roots of unity. Assume also that $f$ is invertible as a meromorphic function on $X$. Therefore, $X_{f,m}$ is noetherian by Proposition \ref{projection} and reduced by Proposition \ref{reduced}. Thus, we can consider resolutions of $X_{f,m}$ in the sense of Definition \ref{emb-resolution}.
	
	Let $\Sigma$ be a closed subset of $V(f)$, and let $h: Y \to X$ be an embedded resolution of $(X,f,\Sigma)$. In \cite[\S 3]{Nemethi00}, Némethi applies the jungian strategy to obtain an embedded resolution of $(X_{f,m},z,p^{-1}(\Sigma))$ from $h$ when $X$ is of dimension two. As we describe below, this procedure admits a direct generalization to arbitrary dimensions using Section \ref{log blow}.
	
	Denote $g \coloneqq h^\flat(f) \in \O(Y)$, and consider the cartesian square
	% https://q.uiver.app/#q=WzAsNCxbMCwwLCJZX3tcXGZ0LG19Il0sWzEsMCwiWF97ZixtfSJdLFswLDEsIlkiXSxbMSwxLCJYIl0sWzAsMSwiaF9tIl0sWzAsMl0sWzIsMywiaCJdLFsxLDMsInAiXV0=
	\[\begin{tikzcd}
		{Y_{g,m}} & {X_{f,m}} \\
		Y & X
		\arrow["{h_m}", from=1-1, to=1-2]
		\arrow[from=1-1, to=2-1]
		\arrow["p", from=1-2, to=2-2]
		\arrow["h", from=2-1, to=2-2]
	\end{tikzcd} \quad . \]
	The morphism $h_m$ is $\mu_m$-equivariant, birational and proper. Let $n: Y_{g,m}^\norm \to Y_{g,m}$ be the normalization. As explained in the previous section, $Y_{g,m}^\norm$ admits a $\mu_m$-equivariant resolution $\pi: \Yb \to Y_{g,m}^{\norm}$ that can be described in terms of the combinatorics of the Denef-Loeser covers of $g$. Moreover, as explained in \cite[\S 11.2]{CLS11}, $\pi$ can be chosen to be an embedded resolution of $(Y_{g,m}^\norm,n^\flat(z),n^{-1} h_m^{-1} p^{-1}(\Sigma))$. Therefore, we have the diagram
	% https://q.uiver.app/#q=WzAsNixbMiwwLCJZX3tcXGZ0LG19Il0sWzMsMCwiWF97ZixtfSJdLFsyLDEsIlkiXSxbMywxLCJYIl0sWzEsMCwiWV57XFxub3JtfV97XFxmdCxtfSJdLFswLDAsIlxcYnJldmV7WX0iXSxbMCwxLCJoX20iXSxbMCwyLCJxIl0sWzIsMywiaCJdLFsxLDMsInAiXSxbNCwwLCJuIl0sWzUsNCwiXFxwaSJdXQ==
	\[\begin{tikzcd}
		{\Yb} & {Y^{\norm}_{g,m}} & {Y_{g,m}} & {X_{f,m}} \\
		&& Y & X
		\arrow["\pi", from=1-1, to=1-2]
		\arrow["n", from=1-2, to=1-3]
		\arrow["{h_m}", from=1-3, to=1-4]
		%\arrow["q", from=1-3, to=2-3]
		\arrow[from=1-3, to=2-3]
		\arrow["p", from=1-4, to=2-4]
		\arrow["h", from=2-3, to=2-4]
	\end{tikzcd} \quad ,\]
	\noindent
	and the composition $\hb \coloneqq h_m \circ n \circ \pi: \Yb \to X_{f,m}$ is a $\mu_m$-equivariant embedded resolution of $(X_{f,m},z,p^{-1}(\Sigma))$.
	
	\subsection{Birational geometry of $X_{f,m}$}
	
	Let $k$ be a perfect field. We now assume that $X$ is normal and that it is endowed with a separated finite type $k$-scheme structure. We will denote by $K_X$ a canonical divisor of $X$. For a $\Q$-divisor $D$ on $X$ such that $K_X+D$ is $\Q$-Cartier, and a divisor $E$ over $X$, we will denote by $a_E(X,D)$ the discrepancy of $E$ with respect to $(X,D)$. When $D = 0$, we will simply write $a_E(X)$ for $a_E(X,0)$. For any $\Q$-Cartier divisor $D$ on $X$ and any proper irreducible curve $C$ on $X$, we will denote by $D \cdot C$ the intersection number of $D$ and $C$. In what follows, we will discuss how the singularities of the minimal model program are preserved under the cyclic cover construction; see \cite[Definition 2.8]{Kollar13} for their definition.
	
	For simplicity, we will denote $X_{f,m}^{\norm}$ by $\Xb$. As usual, we will write $\CC$ and $\CCb$ for the set of irreducible components of $V(f)$ and $V(n^\flat(z))$, respectively. We also introduce the following divisors on $X$ and $\Xb$:
	\[D = \sum_{E \in \CC} E, \quad \quad \Db = \sum_{E \in \CCb} \Ebb.\]
	
	From now on we will assume that the characteristic of $k$ does not divide $m$ and that $k$ contains all $m$-th roots of unity.
	
	%For the definition of the singularities of the MMP, see \cite[Definition 2.8]{Kollar13}.
	
	\begin{lemma} \label{KX}
		We have that
		\[K_{\Xb}+\Db \sim q^\ast(K_X+D).\]
		Moreover, if $v_E(f)$ divides $m$ for every $E \in \CC$, then $\Db = V(n^\flat(z))$ and
		\[K_{\Xb} \sim q^\ast(K_X+D).\]
	\end{lemma}
	\begin{proof}
		Denote by $R$ the ramification divisor of $q$. We have the usual ramification formula
		\[K_{\Xb} \sim q^\ast K_X+R,\]
		and hence,
		\[K_{\Xb} + q^\ast D \sim q^\ast (K_X+D)+R.\]
		For each $E \in \CC$, denote by $e_E$ the ramification index of $q$ at every prime divisor $\Ebb$ such that $q(\Ebb) = E$, which was computed in Proposition \ref{vz}(1). As the characteristic of $k$ does not divide $m$, we have that
		\[R = \sum_{E \in \CC} (e_E-1) \sum_{\substack{\Ebb \in \CCb \\ q(\Ebb) = E}} \Ebb.\]
		Similarly, for every $E \in \CC$, we have
		\[q^\ast(E) = e_E\sum_{\substack{\Ebb \in \CCb \\ q(\Ebb) = E}} \Ebb.\]
		
		These equalities imply that $q^\ast D - R = \Db$, which shows the first claim. If moreover $v_E(f)$ divides $m$ for every $E \in \CC$, then $\Db = V(n^\flat(z))$ by Proposition \ref{vz}(2).
	\end{proof}
	
	\begin{proposition} \label{lc-implies-canonical}
		If $(X,D)$ is log canonical, and $v_E(f)$ divides $m$ for every $E \in \CC$, then $\Xb$ has canonical singularities.
	\end{proposition}
	\begin{proof}
		Let $\Ebb$ be an exceptional divisor over $\Xb$. By \cite[Lemma 2.22]{Kollar13}, there exists an exceptional divisor $E$ over $X$ such that $\Ebb$ maps onto $E$. Denote by $c$ the coefficient of $\Ebb$ in the pullback of $\Db$. By the divisibility assumption and Lemma \ref{KX}, we know that $\Db$ is a principal effective divisor, so $c$ is a positive integer. Also, denote by $e_E$ the ramification index of $q$ at $\Ebb$.
		
		Combining \cite[Lemma 2.5]{Kollar13} and \cite[p. 66]{Kollar13}, we can relate the discrepancies of $\Xb$ and $(X,D)$:
		\[a_{\Ebb}(\Xb) = a_{\Ebb}(\Xb,\Db)+c= \frac{1}{e_E}(a_E(X,D)+1)-1+c.\]
		On one hand, $(X,D)$ is log canonical, so $a_E(X,D) + 1 \geq 0$. On the other hand, we know $c \geq 1$. We therefore conclude that $a_{\Ebb}(\Xb) \geq 0$.
	\end{proof}
	
	\begin{remark} \label{not-canonical}
		\begin{enumerate}
			\item In Proposition \ref{lc-implies-canonical}, one cannot replace \emph{log canonical} by \emph{dlt} and \emph{canonical} by \emph{terminal}. Indeed, if $X = \A^2_{\C}$, $f(x,y) = xy$ and $m = 2$, the pair $(X,D)$ is snc but $X_{f,2}^{\norm} = (xy = z^2)$, which does not have terminal singularities.
			\item In Proposition \ref{lc-implies-canonical}, one cannot omit the divisibility assumption. Indeed, if $X = \A^2_{\C}$, $f(x,y) = xy^2$ and $m = 5$, the pair $(X,D)$ is snc but $X_{f,5}^{\norm}$ is the quotient $\A^2_{\C}/\frac{1}{5}(-2,1)$. The age of $e^{2\pi i/5}$ is $\left(1-\frac{2}{5}\right)+\frac{1}{5} = \frac{4}{5} < 1$, so \cite[Theorem 3.1]{Reid80} implies that $\A^2_{\C}/\frac{1}{5}(-2,1)$ does not have canonical singularities.
		\end{enumerate}
	\end{remark}
	
	\begin{proposition} \label{nef}
		If $K_X+D$ is $\Q$-Cartier, and $v_E(f)$ divides $m$ for every $E \in \CC$, then $K_{\Xb}$ is $\Q$-Cartier and
		\[K_{\Xb} \cdot \Cbb = \deg\big(\Cbb \to q(\Cbb)\big)(K_X+D) \cdot q(\Cbb)\]
		for every irreducible proper curve $\Cbb$ on $\Xb$.
	\end{proposition}
	\begin{proof}
		By Lemma \ref{KX}, we have that
		\[K_{\Xb} \sim q^\ast(K_X+D),\]
		so in particular $K_{\Xb}$ is $\Q$-Cartier. Also, \cite[Proposition 23.77]{GWII} implies that for every irreducible proper curve $\Cbb$ on $\Xb$, we have that
		\[K_{\Xb} \cdot \Cbb = q^\ast(K_X+D) \cdot \Cbb =  \deg\big(\Cbb \to q(\Cbb)\big) (K_X+D) \cdot q(\Cbb).\]
	\end{proof}
	
	\begin{remark} \label{not-nef}
		In Proposition \ref{nef}, one cannot omit the divisibility assumption. Indeed, let $b: X \to \A^2_\C$ be the blow-up of $\A^2_\C$ at the origin, $f \coloneqq b^\flat(xy) \in \O(X)$, and $m=3$. Denote by $E_x$ and $E_y$ the strict transforms of $V(x)$ and $V(y)$, respectively, and by $E$ the exceptional divisor of $b$. By definition, we have that $D = E_x+E_y+E$. Note that $E_x \sim E_y \sim -E$ and $K_X \sim E$, so $K_X +D \sim 0$.
		
		On the other hand, the ramification index of a divisor $\Ebb$ on $\Xb$ such that $q(\Ebb) \in \{E_x,E_y,E\}$ is 3 by Proposition \ref{vz}(1). Thus, we have
		\[K_{\Xb} \sim q^\ast\left(K_X+\left(1-\frac{1}{3}\right)(E_x+E_y+E)\right) \sim \frac{1}{3}q^\ast E.\]
		We take a proper curve $\Cbb$ on $\Xb$ such that $q(\Cbb) = E$. Therefore,
		\[K_{\Xb} \cdot \Cbb = \frac{1}{3} q^\ast E \cdot \Cbb = \frac{1}{3} \deg\big(\Cbb \to E\big) E \cdot q(\Cbb) = \frac{1}{3}E^2 = -\frac{1}{3}.\]
	\end{remark}

	\section{Contact loci and the embedded Nash problem} \label{contact-loci}

	\noindent
	In this section we fix a field $k$ and a $k$-scheme $X$. For every positive integer $m$, we will simply write $\mu_m$ for $\mu_m(k)$.
	
	\subsection{Valuations}
	
	\begin{definition}
		A \textbf{valuation} on $X$ is a pair $(C,v)$, where $C$ is an irreducible component of $X$ and $v: K(C)^\times \to \Z$ is a (not necessarily surjective) valuation such that $v|_{k^\times} = 0$ (here, we view $C$ as a reduced closed subscheme of $X$).
		\begin{enumerate}
			\item The \textbf{index} of $(C,v)$ is the unique nonnegative integer $n$ such that $v(K(C)^\times) = n\Z$.% Therefore, surjective valuations are index one valuations.
			\item The \textbf{valuation ring} of $(C,v)$ is the subring
			\[
			R_v \coloneqq \left\{f \in K(C)^\times \ \middle| \ v(f) \geq 0\right\} \cup \{0\}.
			\]
			\item We say that a point $x \in C$ is a \textbf{center} of $(C,v)$ if $R_v$ dominates $\O_{C,x}$. If the valuation admits a center we will say that the valuation is \textbf{centered}.
		\end{enumerate}
	\end{definition}
	
	\noindent
	For the sake of notation, we will usually drop the component $C$ from the notation, and will simply write $v$ instead of $(C,v)$. 
	
	\begin{remark}
		Given a valuation $(C,v)$ on $X$, there is a one-to-one correspondence between $k$-morphisms $\Spec R_v \to C$ and centers of $(C,v)$. Therefore, a valuation has at most one center if $X$ is separated over $k$, and it has exactly one if $X$ is proper over $k$.
	\end{remark}
	
	\begin{definition} \label{def-div-val}
		Assume that $X$ is reduced and locally of finite type over $k$.
		\begin{enumerate}
			\item A \textbf{divisor} over $X$ will be a triple $(Y,E,h)$, where $Y$ is a normal scheme, $E$ is a prime divisor on $Y$, and $h: Y \to X$ is a proper birational morphism.
			\item Let $(Y,E,h)$ be a divisor over $X$. The irreducible components of $Y$ are disjoint, so there exists a unique component $C'$ containing $E$. Note that $\O_{C',E}$ is a discrete valuation ring, and let $v_E: K(C')^\times \to \Z$ be its associated surjective valuation. On the other hand, $C \coloneqq p(C')$ is an irreducible component of $X$, and we have a field isomorphism $h^\sharp: K(C) \to K(C')$. Therefore, the map $v_{(Y,E,h)}: K(C)^\times \to \Z$ defined by $v_{(Y,E,h)}(f) \coloneqq v_E(p^\sharp(f))$ is a valuation on $X$. A valuation on $X$ of the form $v=nv_{(Y,E,h)}$ for some positive integer $n$ and a divisor $(Y,E,h)$ over $X$ is called \textbf{divisorial}.
		\end{enumerate}
	\end{definition}
	
	\noindent
	When $Y$ and $h$ are clear, we will simply write $E$ instead of $(Y,E,h)$ and $v_E$ instead of $v_{(Y,E,h)}$.
	
	\begin{remark}
		\begin{enumerate}
			\item With the same notation as in Definition \ref{def-div-val}, the integer $n$ is the index of the divisorial valuation $v$, and the image by $h$ of the generic point of $E$ is a center.
			\item Suppose that $X$ is separated over $k$, and let $(Y_i,E_i,h_i)$, $i=1,2$, be two divisors over $X$ and $n_i$, $i=1,2$, two positive integers. The divisorial valuations $n_iv_{(Y_i,E_i,h_i)}$, $i=1,2$, are equal if and only if $n_1=n_2$ and there exists a normal scheme $Y$ and proper birational morphisms $g_i: Y \to Y_i$, $i=1,2$, such that:
			\begin{enumerate}
				\item $h_1 \circ g_1 = h_2 \circ g_2$.
				\item $\overline{g_1^{-1}(\dom g_1^{-1} \cap E_1)} = \overline{g_2^{-1}(\dom g_2^{-1} \cap E_2)}$.
			\end{enumerate}
		\end{enumerate}
	\end{remark}
	
	\begin{definition}
		Let $v$ be a valuation on $X$, $Z$ a closed subscheme of $X$, and $m$ a positive integer. Suppose that $v$ is centered and that the center $x$ is unique.
		\begin{enumerate}
			\item Denote by $\I$ the quasicoherent ideal of $\O_X$ associated to $Z$. We define the \textbf{valuation} of $Z$ as
			\[
			v(Z) \coloneqq \inf\left\{v(f) \ \middle| \ f \in \I_{x}-\{0\} \right\}.
			\]
			\item We say that $v$ is an \textbf{$m$-valuation} of $(X,Z)$ if $v(Z) = m$.
			\item Assume that $X$ is reduced and locally of finite type. A divisor $E$ over $X$ is said to be an \textbf{$m$-divisor} of $(X,Z)$ if $v_E(Z)$ divides $m$.
		\end{enumerate}
	\end{definition}
	
	\begin{remark}
		\begin{enumerate}
			\item In the definition of $m$-valuation, we deviate from \cite[Definition 1.9]{BdlB+24}.
			\item Assume that $X$ is reduced and locally of finite type and let $v = nv_E$ be a divisorial valuation on $X$. Note that $v$ is an $m$-valuation of $(X,Z)$ if and only if $E$ is an $m$-divisor of $(X,Z)$ and $n = \frac{m}{v_E(Z)}$.
		\end{enumerate}
	\end{remark}
	
	\begin{definition}[\cite{McLean19}] \label{embedded}
		Suppose that $X$ is reduced, separated and of finite type over $k$. Let $Z$ be a closed subscheme of $X$ and $m$ a positive integer. An embedded resolution $h$ of $(X,Z)$ is said to be \textbf{$m$-separating} if for every pair of different intersecting divisors $E, F$ contained in the support of $h^{-1}(Z)$, we have that $v_E(Z)+v_F(Z) > m$.
	\end{definition}
	
	\begin{remark}
		Arguing as in the proof of \cite[Lemma 2.9]{BBLN22}, one can obtain an $m$-separating embedded resolution of $(X,Z)$ from an ordinary embedded resolution by further blowing-up.
	\end{remark}
	
	\begin{definition}
		Suppose that $k$ is perfect and $X$ is reduced, separated and of finite type over $k$. We say that a divisorial valuation $v$ of $X$ is \textbf{essential} if $v$ for every resolution $h: Y \to X$ of $X$ there is the center of $v$ in $Y$ is the generic point of an irreducible component of $h^{-1}(X_\sing)$.
	\end{definition}
	
	\begin{definition} \label{def-m-essential}
		Suppose that $k$ is perfect and $X$ is reduced, separated and of finite type over $k$. Let $Z$ be a closed subscheme of $X$, $\Sigma$ a closed subset of $Z$, and $m$ a positive integer. We say that a divisorial valuation $v$ of $X$ is \textbf{$m$-essential} for $(X,Z,\Sigma)$ if $v$ is an $m$-valuation and for every embedded resolution $h: Y \to X$ of $(X,Z,\Sigma)$ there is at least one $E \in \CC_\Sigma$ with $v(E) > 0$ and the center of $v$ in $Y$ is the generic point of a connected component of
		\[\bigcap_{v(E) > 0} E - \bigcup_{v(E) = 0} E.\]
	\end{definition}
%	\begin{definition}[\cite{dFD16}]
%		Suppose that $X$ is reduced and of finite type over $k$. We say that a divisorial valuation $v$ on $X$ is \textbf{terminal} is there exists a divisor $(Y,E,h)$ over $X$ such that $p: Y \to X$ is a minimal model over $X$ and $v = nv_{(Y,E,h)}$ for some positive integer $n$.
%	\end{definition}
%	
%	\begin{definition}[\cite{BdlB+24}]
%		Suppose that $X$ is reduced and of finite type over $k$, and let $D$ be a $\Q$-divisor on $X$. We say that a divisorial valuation $v$ on $X$ is \textbf{dlt} if there exists a divisor $(Y,E,h)$ over $X$ such that the pair $(Y,D')$ is dlt, $K_{Y}+D'$ is $p$-nef and $v = nv_{(Y,E,h)}$ for some positive integer $n$. Here, $D'$ denotes the divisor $p^{-1}_\ast D + \Exc p$.
%	\end{definition}
	
	\subsection{Arc spaces}
	
	We now recall the basic properties of arc spaces. For a comprehensive treatment, see \cite{MI} or \cite{EM09}.
	
	\begin{definition-proposition}
		For every integer $m \geq 0$, there exists a unique $k$-scheme $\L_m(X/k)$ such that for every $k$-scheme $S$ we have a functorial identification
		\[
		\L_m(X/k)(S) = X\left(S \times_k \frac{k[t]}{\langle t^{m+1} \rangle}\right).
		\]
		This $k$-scheme is known as the \textbf{$m$-jet scheme} of $X$.
	\end{definition-proposition}
	
	Given $m \geq n \geq 0$, the natural $k$-algebra homomorphism
	\[\frac{k[t]}{\langle t^{m+1} \rangle} \longrightarrow \frac{k[t]}{\langle t^{n+1} \rangle}\]
	induces the \emph{truncation} $k$-morphism
	\[\tau^m_n: \L_m(X/k) \longrightarrow \L_n(X/k).\]
	
	\begin{definition-proposition}
		\begin{enumerate}
			\item The truncation morphisms form an inverse system in the category of $k$-schemes.
			\item The truncation morphisms are affine.
			\item The inverse limit
			\[
			\L_\infty(X/k) = \lim_{\longleftarrow} \L_m(X/k)
			\]
			exists in the category of $k$-schemes. This $k$-scheme is known as the \textbf{arc space} of $X$.
		\end{enumerate}
	\end{definition-proposition}
	
	For every $m \geq 0$, there are natural truncation morphisms
	\[
	\tau_m: \L_\infty(X/k) \longrightarrow \L_m(X/k)
	\]
	compatible with the truncation morphisms of jet schemes.
	
	The arc space construction is functorial, i.e. if $h: Y \to X$ is a morphism of $k$-schemes, then there exists a unique morphism $h_\infty: \L_\infty(Y/k) \to \L_\infty(X/k)$ compatible with truncation morphisms.
	
	\begin{definition}
		Let $K$ be a field extension of $k$. A \textbf{$K$-arc} of $X$ is a $\Kt$-point of $X$.%$k$-morphism $\Spec \Kt \to X$.
	\end{definition}
	
	By construction, the $K$-points of $\L_\infty(X/k)$ correspond to the $K$-arcs of $X$. Therefore, there is a natural bijection
	\[\L_\infty(X/k) \longrightarrow \lim_{\longrightarrow} X(\Kt),\]
	where the direct limit is over the category of field extensions of $k$. When a $K$-arc corresponds to a point $\gamma$ of $\L_\infty(X/k)$, we will say that it \emph{represents} $\gamma$.
	
	\begin{definition}
		Let $\gamma$ be a point of $\L_\infty(X/k)$, and take a field extension $K$ of $k$ and a $K$-arc $\Spec \Kt \to X$ representing $\gamma$. We define the \textbf{base} and the \textbf{generic} point of $\gamma$ to be the image of the closed and the generic point of $\Spec \Kt$, and will be denoted by $\gamma(0)$ and $\gamma(\eta)$, respectively.
	\end{definition}
	
	\begin{definition}
		\begin{enumerate}
			\item We say a point of $\L_\infty(X/k)$ is \textbf{fat} if its generic point is a maximal point of $X$.
			\item A locally closed irreducible subset of $\L_\infty(X/k)$ is said to be \textbf{fat} if its generic point is fat.
			\item Let $\gamma$ be a fat point of $\L_\infty(X/k)$, and denote by $C$ the closure of its generic point. Take a field extension $K$ of $k$ and a $K$-arc $\Spec \Kt \to X$ representing $\gamma$. We have a field homomorphism $\gamma^\sharp: K(C) \to K(\!(t)\!)$. Denoting by $v_t$ the $t$-adic valuation on $K(\!(t)\!)$, the map $v_\gamma: K(C)^\times \to \Z$ defined by $v_\gamma(f) = v_t(\gamma^\sharp(f))$ is a valuation on $X$. Valuations on $X$ obtained in this way are called \textbf{arc valuations}.
		\end{enumerate}
	\end{definition}
	
	\begin{remark}
		Let $\gamma$ be a fat point of $\L_\infty(X/k)$. The base point of $\gamma$ is a center of the valuation $v_\gamma$. On the other hand, note that the index of $v_\gamma$ may not be one.
	\end{remark}
	
	%For example, every divisorial valuation may be seen as an arc valuation. Indeed, let $(Y,E,h)$ be a divisor over $X$, and $n$ a positive integer.
	
%	\begin{definition}
%		Let $v$ be a valuation on $X$. We define the \textbf{maximal divisorial set} $C(v)$ of $v$ to be the closure of the set of fat arcs $\gamma$ of $\L_\infty(X/k)$ such that $v_\gamma = v$.
%	\end{definition}
%	
%	\begin{proposition}
%		Let $(Y,E,h)$ be a divisor over $X$ and $n$ a positive integer. Let $v \coloneqq nv_{(Y,E,h)}$ be the corresponding valuation. If $Y$ and $E$ (with its reduced subscheme structure) are smooth over $k$, then
%		\[C(v) = \overline{p_\infty\left(\X_n(Y,E)\right)} = \overline{p_\infty\left(\X_{\geq n}(Y,E)\right)}.\]
%	\end{proposition}

	\subsection{Classical Nash problem}
	
	We now assume that $k$ is perfect and $X$ is reduced, separated and of finite type over $k$.
	
	\begin{definition}
		The \textbf{Nash space} of $X$ is the closed subset $\tau_0^{-1}(X_\sing)$. The valuations of the form $v_\alpha$ for the generic point $\alpha$ of a fat irreducible component of the Nash space of $X$ are called \textbf{Nash valuations} of $X$.
	\end{definition}
	
	\begin{remark}
		Ishii and Kollár show in \cite{IK03} that if $X$ admits a resolution of singularities which is an isomorphism away from $X_\sing$ and whose exceptional locus is of pure codimension one (e.g. if $k$ is of characteristic zero or $X$ is a toric variety), then every irreducible component of the Nash space of $X$ which is not contained in $\L_\infty(X_\sing/k)$ is fat. Moreover, in loc. cit. they also show that if $k$ is of characteristic zero, then no irreducible component of the Nash space is contained in $\L_\infty(X_\sing/k)$, and hence they are all fat.
	\end{remark}
	
	\begin{proposition}[\cite{IK03}, \cite{Nash95}]
		Every Nash valuation of $X$ is an essential valuation.
	\end{proposition}
	
	\noindent
	\textbf{Classical Nash problem.} Determine which essential valuations of $X$ are Nash.

	\subsection{Contact loci}
	
	\begin{definition}
		Let $\gamma$ be a point in  $\L_\infty(X/k)$, and take a field extension $K$ of $k$ and a $K$-arc $\Spec \Kt \to X$ representing $\gamma$. The scheme-theoretic inverse image of $Z$ is a closed subscheme $V(t^e)$ of $\Spec \Kt$ for some $e \in \N \cup \{\infty\}$ (here, we follow the convention that $t^\infty = 0$). The integer $e$ is known as the \textbf{intersection number} between $\gamma$ and $Z$, and will be denoted by $\gamma \cdot Z$.
	\end{definition}
	
	\begin{definition}
		Let $Z$ be a closed subscheme of $X$, and $\Sigma$ a closed subset of $Z$. For every positive integer $m$, the \textbf{$m$-contact locus} of $(X,Z,\Sigma)$ is
		\[
		\X_m = \X_m(X,Z,\Sigma) = \{\gamma \in \L_\infty(X/k) \ | \ \gamma \cdot Z = m, \ \gamma(0) \in \Sigma\}.
		\]
	\end{definition}
	
	\begin{notation}
		Following Notation \ref{notation-z-sigma}(1), when $\Sigma = Z$, we will abbreviate $\X_m(X,Z,Z)$ by $\X_m(X,Z)$. Similarly, when $Z = V(f)$ for some $f \in \O(X)$, we will write $\X_m(X,f,\Sigma)$ or even $\X_m(f,\Sigma)$ for $\X_m(X,V(f),\Sigma)$.
	\end{notation}
	
	\begin{remark} \label{important-cl}
		Assume that $X$ is locally of finite type over $k$. In practice, the two $m$-contact loci we will be interested in are $\X_m(X,Z,Z_\sing)$ and $\X_m(X,Z)$. Note that the latter is a particular case of the former, for given any integer $a > 1$, we have that $\X_m(X,Z) = \X_{am}(X,Z_a,(Z_a)_\sing)$. Here, $Z_a$ denotes the $a$-th thickening of $Z$.
	\end{remark}
	Analogously, we also introduce $\X_{>m}$ for every $m \in \N$, so $\X_m = \X_{>m-1} - \X_{>m}$. Note that
	\[
	\X_{>m} = \tau_m^{-1}(\L_m(Z/k)) \cap \tau_0^{-1}(\Sigma),
	\]
	so if $\Sigma$ comes with a closed subscheme structure, $\X_{>m}$ will have a natural closed subscheme structure, and hence $\X_m$ will have a natural locally closed subscheme structure.
	
	\subsection{Reduction to divisors}
	
	The following tells us that when studying contact loci we can always assume that $Z$ is an effective Cartier divisor.
	
	\begin{proposition} \label{red-div}
		Let $Z$ be a closed subscheme of $X$, $\Sigma$ a closed subscheme of $Z$, and $m$ a positive integer. Let $b: \Bl_ZX \to X$ be the blow-up of $X$ with center $Z$, and $D \coloneqq b^{-1}(Z)$. Then the pullback of $\X_m(X,Z,\Sigma)$ by $b_\infty$ is $\X_m(\Bl_ZX,D,b^{-1}(\Sigma))$, and the restriction
		\[
		b_\infty: \X_m(\Bl_ZX,D,b^{-1}(\Sigma)) \longrightarrow \X_m(X,Z,\Sigma)
		\]
		is an isomorphism.
	\end{proposition}
	\begin{proof}
		The assertion is local, so we may assume that $X$ is affine, i.e. $X = \Spec A$ and $Z=V(\a)$ for a $k$-algebra $A$ and an ideal $\a$ of $A$. Therefore, $\Bl_ZX = \Proj B$, where $B = \bigoplus_{d \in \N} \a^d$.
		
		The open subsets $D_+(f) = \Spec B_{(f)}$, where $f$ runs through the elements of $\a$ (i.e. the degree one elements of $B$), form an open covering of $\Bl_ZX$. Consider the polynomial algebra $A[y_g \ | \ g \in \a]$. %As explained in \cite[p. 414-415]{GWI},
		The $A$-algebra homomorphism
		\[A[y_g \ | \ g \in \a] \longrightarrow B_{(f)}; \quad \quad y_g \longmapsto \frac{g}{f}\]
		is surjective with kernel
		\[I_f \coloneqq \left\{p \in A[y_g] \ | \ f^ep \in \langle fy_g - g \ \middle| \ g \in \a \rangle\text{ for some } e \in \N\right\}.\]
		Therefore, the morphism
		\begin{equation} \label{blow-up-isom}
			D_+(f) = \Spec B_{(f)} \longrightarrow \Spec \frac{A[y_g \ | \ g \in \a]}{I_f} = V(I_f) \subseteq X \times_k \A^\a_k
		\end{equation}
		is an $X$-isomorphism. Moreover, under this identification, $D \cap D_+(f)$ corresponds to the closed subscheme
		\[
		V\left(\frac{\langle f \rangle+I_f}{I_f}\right).
		\]
		Similarly, for each $f \in \a$, the subset
		\[
		\X_{m,f} \coloneqq \{\gamma \in \X_m(X,Z,\Sigma) \ | \ \gamma \cdot V(f) = m\}
		\]
		is an open subset of $\X_m(X,Z,\Sigma)$, and $\{\X_{m,f}\}_{f \in \a}$ is an open covering of $\X_m(X,Z,\Sigma)$.
		
		The pullback of $\X_{m,f}$ by $b_\infty$ is $\X_m(D_+(f), D \cap D_+(f), p^{-1}(\Sigma) \cap D_+(f))$, and the restriction
		\[
		b_\infty: \X_m(D_+(f), D \cap D_+(f), p^{-1}(\Sigma) \cap D_+(f)) \longrightarrow \X_{m,f}
		\]
		is an isomorphism. Indeed, under the identification (\ref{blow-up-isom}), the inverse image of an $R$-arc $\gamma(t)$ of $\X_{m,f}$ is $\left(\gamma(t),\left(\frac{g(\gamma(t))}{f(\gamma(t))}\right)_{g \in \a}\right)$.
	\end{proof}
	
	\begin{remark}
		Suppose that $X$ is locally of finite type over $k$. As explained in Remark \ref{important-cl}, the contact locus we will deal with is $\X_m(X,Z,Z_\sing)$. According to Proposition \ref{red-div}, to be able to reduce its study to effective Cartier divisors, we also need $b^{-1}(Z_\sing) = D_\sing$ to hold. This will happen, for example, if the embedding $Z \hookrightarrow X$ is regular. Indeed, as explained for instance in \cite[Remark 19.34]{GWII}, the restriction $b: D \to Z$ is isomorphic over $Z$ to the projectivization of the conormal sheaf $\mathcal{N}_{Z/X}$. Since $\mathcal{N}_{Z/X}$ is finite locally free $\O_Z$-module, the latter is locally given by $\P^{c-1}_Z$, where $c$ is the codimension of $Z \hookrightarrow X$. Hence the claim follows.
	\end{remark}
	
	\subsection{Reduction to $m=1$} \label{reduction}
	
	Let $f \in \O(X)$ and $m$ a positive integer, and consider the cover $X_{f,m}$ constructed in Section \ref{covering}, which came with a natural morphism $p: X_{f,m} \to X$ and a natural function $z \in \O(X_{f,m})$.
	
	Let $\Sigma$ be a closed subscheme of $V(f)$. We will show that $\X_m = \X_m(X,f,\Sigma)$ and $\X_1 = \X_1(X_{f,m},z,p^{-1}(\Sigma))$ and their irreducible components are closely related. Note that the $\mu_m$-action on $X_{f,m}$ induces a $\mu_m$-action on $\L_\infty(X_{f,m}/k)$, which in turn restricts to a $\mu_m$-action on $\X_1$.
	
	\begin{lemma} \label{p_infty}
		Assume that the characteristic of $k$ does not divide $m$, and that $k$ contains all $m$-th roots of unity. The pullback of $\X_m$ by $p_\infty$ is $\X_1$, so $p_\infty$ restricts to a morphism
		\[
		p_\infty: \X_1 \longrightarrow \X_m.
		\]
		It satisfies the following properties:
		\begin{enumerate}[label=(\arabic*)]
			\item \label{p_infty1} The morphism $p_\infty$ is a surjective finite étale morphism.
			\item The pair $(\X_m,p_\infty)$ is the quotient of $\X_1$ by $\mu_m$.
			\item \label{p_infty2}If $C'$ is a closed irreducible subset of $\X_1$, then $p_\infty(C')$ is a closed irreducible subset of $\X_m$.
			\item \label{p_infty3} If $C'$ is an irreducible component of $\X_1$, then $p_\infty(C')$ is an irreducible component of $\X_m$.
			\item \label{p_infty4} Let $C_1'$, $C_2'$ be two closed irreducible subsets of $\X_1$. Then $p_\infty(C'_1)$ is contained in $p_\infty(C'_2)$ if and only if $C_1'$ is contained in $\zeta \cdot C_2'$ for some $\zeta \in \mu_m$.
			\item \label{p_infty5} Let $C_1'$, $C_2'$ be two closed irreducible subsets of $\X_1$. Then $p_\infty(C'_1) = p_\infty(C'_2)$ if and only if $C_1' = \zeta \cdot C_2'$ for some $\zeta \in \mu_m$.
			\item \label{p_infty6} If $C$ is a closed irreducible subset of $\X_m$, then there exists a closed irreducible subset $C'$ of $\X_1$ such that $p_\infty(C') = C$.
			\item \label{p_infty7} If $C$ is an irreducible component of $\X_m$, then there exists an irreducible component $C'$ of $\X_1$ such that $p_\infty(C') = C$.
		\end{enumerate}
	\end{lemma}
	\begin{proof}
		(1) As in Section \ref{covering-def}, we have the morphisms
		\begin{align*}
			f_\infty: \L_\infty(X/k) & \longrightarrow \L_\infty(\A^1_w/k), \\
			m_\infty: \L_\infty(\A^1_z/k) & \longrightarrow \L_\infty(\A^1_w/k),
		\end{align*}
		which restrict over $\X_m(\A^1_w,w)$ to morphisms
		\begin{align*}
			f_\infty: \X_m & \longrightarrow \X_m(\A^1_w,w), \\
			m_\infty: \X_1(\A^1_z,z) & \longrightarrow \X_m(\A^1_w,w),
		\end{align*}
		respectively. Note that $\X_1$ is isomorphic to the fiber product
		\[\X_m \times_{\X_m(\A^1_w,w)} \X_1(\A^1_z,z),\]
		and that under this isomorphism, the morphism $p_\infty$ corresponds to the projection over $\X_m$. Therefore, it suffices to check that the restriction of $m_\infty$ over $\X_m(\A^1_w,w)$ is surjective, finite and étale. In turn, there is a commutative diagram
		% https://q.uiver.app/#q=WzAsNCxbMCwwLCJcXFhfMShcXEFeMV96LHopIl0sWzEsMCwiXFxYX20oXFxBXjFfdyx3KSJdLFswLDEsIlxcTF9cXGluZnR5KFxcQV4xX3otXFx7MFxcfS9rKSJdLFsxLDEsIlxcTF9cXGluZnR5KFxcQV4xX3ctXFx7MFxcfS9rKSJdLFswLDEsIm1fXFxpbmZ0eSJdLFswLDIsIlxcd3IiXSxbMiwzLCJtX1xcaW5mdHkiXSxbMSwzLCJcXHdyIl1d
		\[\begin{tikzcd}
			{\X_1(\A^1_z,z)} & {\X_m(\A^1_w,w)} \\
			{\L_\infty(\A^1_z-\{0\}/k)} & {\L_\infty(\A^1_w-\{0\}/k)}
			\arrow["{m_\infty}", from=1-1, to=1-2]
			\arrow["\wr", from=1-1, to=2-1]
			\arrow["\wr", from=1-2, to=2-2]
			\arrow["{m_\infty}", from=2-1, to=2-2]
		\end{tikzcd} \quad ,\]
		where the vertical arrows are isomorphisms. Therefore, it is enough to verify that the second horizontal arrow is surjective, finite and étale, cf. \cite[Corollary 3/3.7.3(ii)]{MI}. Surjectivity is clear. We write
		\begin{align*}
			\L_\infty(\A^1_z-\{0\}/k) & = \Spec A = \Spec k[a_0,a_1,a_2,\dots,a_0^{-1}], \\
			\L_\infty(\A^1_w-\{0\}/k) & = \Spec B = \Spec k[b_0,b_1,b_2,\dots,b_0^{-1}].
		\end{align*}
		The morphism $m_\infty$ corresponds to a $k$-algebra homomorphism $B \to A$ which maps $b_0$ to $a_0^m$, and $b_i$ with $i \geq 1$ to a polynomial in $A$ of the form $ma_0^{m-1}a_i+r_i$ for some $r_i \in k[a_0,\dots,a_{i-1}]$. It follows that
		\[A = \frac{B[a_0]}{\langle a_0^m-b_0 \rangle}\]
		as $A$-algebras. This is a finite étale $A$-algebra by \cite[Proposition 18.38]{GWII}.

		(2) By \cite[Proposition A7.1.3(4)]{KM85} and the discussion above, we only need to check that $(\X_m(\A^1_w,w),m_\infty)$ is the quotient of $\X_1(\A^1_z,z)$ by $\mu_m$, which is immediate.
		
		(3) Obvious because $p_\infty$ is closed by \ref{p_infty1}.
		
		(4) Let $C'$ be an irreducible component of $\X_1$. By \ref{p_infty1}, $p_\infty$ is finite and étale, so in particular it is closed and flat. By \cite[Lemma 14.9]{GWI}, $p_\infty(C')$ is an irreducible component of $\X_m$.
		
		(5) Let $C'_1$ and $C'_2$ be two closed irreducible subsets of $\X_1$. Denote by $\alpha_1'$ the generic point of $C_1'$. If $p_\infty(C'_1)$ is contained in $p_\infty(C'_2)$, then there exists $\alpha_2' \in C_2'$ such that $p_\infty(\alpha_1') = p_\infty(\alpha_2')$. Hence there exists $\zeta \in \mu_m$ such that $\alpha_1' = \zeta \cdot \alpha_2'$. We conclude that $C_1'$ is contained in $\zeta \cdot C_2'$. The converse statement holds because $p_\infty$ preserves the $\mu_m$-action.
		
		(6) Let $C'_1$ and $C'_2$ be two closed irreducible subsets of $\X_1$ such that $p_\infty(C_1') = p_\infty(C_2')$. By \ref{p_infty4}, there exist $\zeta,\eta \in \mu_m$ such that $C_1'$ is contained in $\zeta \cdot C_2'$ and $C_2'$ is contained in $\eta \cdot C_1'$. Hence $C_2'$ is contained in $\zeta\eta \cdot C_2'$. It then follows that $C_2' = \zeta\eta \cdot C_2'$. Therefore, the inclusion $C_2' \subseteq \eta \cdot C_1'$ becomes $\zeta \cdot C_2' \subseteq C_1'$.
		
		(7) Obvious because $p_\infty$ is surjective and closed by \ref{p_infty1}.
		
		(8) Since $p_\infty$ is surjective, we have that
		\[
		\X_m = \bigcup_{C'} p_\infty(C'),
		\]
		where $C'$ runs over the irreducible components of $\X_1$. Hence, every irreducible component of $\X_m$ is of the form $p_\infty(C')$ for some $C'$.
	\end{proof}
	
	\subsection{Embedded Nash problem}
	
	%Let $(X,Z,\Sigma)$, and assume that $X$ is reduced and of finite type. %, and that $X_\sing$ is contained in $Z$ but that $Z$ does not contain any irreducible component of $X$.
	We now assume that $k$ is perfect and $X$ is reduced, separated and of finite type over $k$. Let $Z$ be a closed subscheme of $X$, $\Sigma$ a closed subset of $Z$, and $m$ a positive integer.
	
	The $m$-contact locus will provide us with a source of $m$-essential valuations, see Definition \ref{def-m-essential}.
	
	\begin{definition}
		The valuations of the form $v_\alpha$ for the generic point $\alpha$ of a fat irreducible component of $\X_m$ are called \textbf{$m$-contact valuations} of $(X,Z,\Sigma)$.
	\end{definition}
	
	\begin{proposition} \label{contact-are-essential}
		Every $m$-contact valuation of $(X,Z,\Sigma)$ is an $m$-essential valuation.
	\end{proposition}
	\begin{proof}
		Let $h: Y \to X$ be any embedded resolution of $(X,Z,\Sigma)$. We will call a pair $w=((w_E)_E,S)$ an \emph{$m$-admissible tuple} of $h$, where $(w_E)_E \in \N^\CC$ satisfies
		\[\sum_{E \in \CC} v_E(Z)w_E = m,\]
		$S$ is a connected component of
		\[\bigcap_{w_E > 0} E - \bigcup_{w_E = 0} E,\]
		and there is at least one $E \in \CC_\Sigma$ with $w_E > 0$. For each such tuple $w$, we will denote
		\[
		\X_{m,w} \coloneqq h_\infty\left(\bigcap_{E \in \CC} \X_{w_E}(Y,E) \cap \tau_0^{-1}(S)\right).
		\]
		The fact that $\Exc h + h^{-1}(Z)$ is snc implies that $\X_{m,w}$ is (nonempty and) irreducible. The valuative criterion of properness implies that
		\[
		\X_m = \big(\L_\infty(h(\Exc h)/k) \cap \X_m\big) \cup \ \bigsqcup_{w} \X_{m,w},
		\]
		where $w$ runs over the $m$-admissible tuples. Therefore, every generic point $\alpha$ of a fat irreducible component of $\X_m$ is of the form $\alpha = h_\infty(\eta)$, where $\eta$ is the generic point of 
		\[
		\bigcap_{E \in \CC} \X_{w_E}(Y,E) \cap \tau_0^{-1}(S)
		\]
		for some $m$-admissible tuple $w=((w_E)_E,S)$. The center of $\alpha$ in $Y$ is $\eta(0)$, which is the generic point of $S$.
		
		Therefore, it only remains to show that the valuation $v_\alpha$ is divisorial. Now choose an $m$-separating embedded resolution $h: Y \to X$ of $(X,Z,\Sigma)$. The fact that $h$ is $m$-separating implies that the $m$-admissible tuple $w = ((w_E)_E,S)$ associated to $\alpha$ is of the form
		\[
		w_F =
		\begin{cases}
			m/v_E(Z), \ & F=E \\
			0, \ & F \neq E
		\end{cases} \ , \quad \quad \quad
		S = E^\circ,
		\]
		for some $m$-divisor $E \in \CC_\Sigma$. 
		
		Therefore, $\alpha = h_\infty(\eta)$, where $\eta$ is the generic point of $\X_{\frac{m}{v_E(Z)}}(Y,E)$. Hence, $v_\alpha = \frac{m}{v_E(Z)}v_E$ (cf. \cite[Proposition 3.4]{Ishii05}).
	\end{proof}
	
	\begin{remark}
		The proof of Proposition \ref{contact-are-essential} also shows that if there exists an $m$-separating resolution of $(X,Z,\Sigma)$ which is an isomorphism over $X-Z$ (e.g. if $k$ is of characteristic zero and $Z$ contains all singular points of $X$), then every irreducible component of $\X_m$ is fat.
	\end{remark}
	
	The problem we address in this paper is the following: \\
	
	\noindent
	\textbf{Embedded Nash problem.} Determine which $m$-essential valuations of $(X,Z,\Sigma)$ are $m$-contact. \\
	
	It was first suggested in \cite[p. 1239]{ELM04}, and addressed in depth in \cite{BdlB+24} assuming that $X$ is smooth and $Z$ is an effective Cartier divisor.
	
	In practice, we will proceed as follows. Let $h: Y \to X$ be an $m$-separating embedded resolution of $(X,Z,\Sigma)$. For every $m$-divisor $E \in \CC_\Sigma$, we define the subset
	\[\X_{m,E} = h_\infty\left(\X_{\frac{m}{v_E(Z)}}(Y,E) \cap \tau_0^{-1}(E^\circ)\right)\]
	of $\X_m$. Our goal is to determine the $m$-divisors $E \in \CC_\Sigma$ such that the closure of $\X_{m,E}$ in $\X_m$ is an irreducible component of $\X_m$.
	
	Related to this, we will also address the problem of determining given two arbitrary $m$-divisors $E, E' \in \CC_\Sigma$, if $\X_{m,E}$ is contained in the closure of $\X_{m,E'}$ or not. This is stronger than the embedded Nash problem, and it is closely related to the generalized Nash problem of Ishii \cite[3.10]{Ishii05}, cf. \cite{BPP17}.
	
	\subsection{Reduction to the classical Nash problem} \label{section-classical}
	
	We will now see that the embedded Nash problem can be reduced to a classical Nash problem in the interesting cases. Assume that $k$ is perfect and $X$ is reduced, separated and of finite type over $k$. Let $Z$ be a closed subscheme of $X$, $\Sigma$ a closed subset of $Z$, and $m$ a positive integer. Suppose that the characteristic of $k$ does not divide $m$, and that $k$ contains all $m$-th roots of unity.
	
	By Proposition \ref{red-div}, we may assume that $Z$ is an effective Cartier divisor. Moreover, the embedded Nash problem is local, so we may assume that $Z$ is actually a principal effective Cartier divisor, i.e. $Z = V(f)$ for some $f \in \O(X)$ which is invertible as a meromorphic function on $X$.

	Let $h: Y \to X$ be an $m$-separating embedded resolution of $(X,f,\Sigma)$. We keep the same notation as in Section \ref{section-resolution}, so we have the following diagram: 
	% https://q.uiver.app/#q=WzAsNixbMiwwLCJZX3tnLG19Il0sWzMsMCwiWF97ZixtfSJdLFsyLDEsIlkiXSxbMywxLCJYIl0sWzEsMCwiWV57XFxub3JtfV97ZyxtfSJdLFswLDAsIlxcYnJldmV7WX0iXSxbMCwxLCJoX20iXSxbMCwyXSxbMiwzLCJoIl0sWzEsMywicCJdLFs0LDAsIm4iXSxbNSw0LCJcXHBpIl0sWzQsMiwicSIsMl1d
	\[\begin{tikzcd}
		{\breve{Y}} & {Y^{\norm}_{g,m}} & {Y_{g,m}} & {X_{f,m}} \\
		&& Y & X
		\arrow["\pi", from=1-1, to=1-2]
		\arrow["n", from=1-2, to=1-3]
		\arrow["q"', from=1-2, to=2-3]
		\arrow["{h_m}", from=1-3, to=1-4]
		\arrow[from=1-3, to=2-3]
		\arrow["p", from=1-4, to=2-4]
		\arrow["h", from=2-3, to=2-4]
	\end{tikzcd}\]
	The composition $\hb: \Yb \to X_{f,m}$ is a $\mu_m$-equivariant embedded resolution of \linebreak[4]\mbox{$(X_{f,m},z,p^{-1}(\Sigma))$}.
	
	As in Section \ref{reduction}, we will denote $\X_m = \X_m(X,f,\Sigma)$ and $\X_1 = \X_1(X_{f,m},z,p^{-1}(\Sigma))$. We will use bars to denote closures in $\X_m$ or $\X_1$.
	
	\begin{lemma} \label{translation}
		Let $E \in \CC_\Sigma$ be an $m$-divisor. Let $\Eb \in \Cb$ be a divisor such that $q\pi(\Eb) = E$. Then $\Eb \in \Cb_{p^{-1}(\Sigma)}$, it is a 1-divisor, and
		\[
		p_\infty(\overline{\X_{1,\Eb}}) = \overline{\X_{m,E}}.
		\]
		Also, let $\Eb$ and $\Eb'$ be two such divisors. Then there exists $\zeta \in \mu_m$ such that $\zeta \cdot \Eb = \Eb'$.
	\end{lemma}
	\begin{proof}
		For every $E \in \CC$, we write
		\[
		\pi^{-1}q^{-1}(E) = \sum_{\Eb \in \Cb} k_{E,\Eb}\Eb,
		\]
		and we show that $k_{E,\Eb} = \frac{m}{\gcd\{m,v_E(f)\}}$ for every $\Eb \in \Cb$ such that $q\pi(\Eb) = E$. Indeed, we have the following equality of divisors in $\Yb$:
		\begin{align*}
			\sum_{\Eb \in \Cb} mv_{\Eb}(z)\Eb & = \pi^{-1}n^{-1}V(z^m) = \pi^{-1}q^{-1}V(g) = \pi^{-1}q^{-1}\left(\sum_{E \in \CC}v_E(f)E\right) = \\
			& = \sum_{E \in \CC} v_E(f)\pi^{-1}q^{-1}(E) = \sum_{E \in \CC} v_E(f)\sum_{\Eb \in \Cb} k_{E,\Eb}\Eb = \\
			& = \sum_{\Eb \in \Cb} \left(\sum_{E \in \CC}v_E(f)k_{E,\Eb}\right)\Eb.
		\end{align*}
		It follows that for every $\Eb \in \Cb$, we have that
		\[
		mv_{\Eb}(z) = \sum_{E \in \CC} v_E(f)k_{E,\Eb}.
		\]
		Note that $k_{E,\Eb} = 0$ if $q\pi(\Eb)$ is not contained in $E$. Therefore, if $E \in \CC$ and $\Eb \in \Cb$ are such that $E = q\pi(\Eb)$, we conclude that $mv_{\Eb}(z) = v_E(f)k_{E,\Eb}$. By Proposition \ref{vz}(2) we know that $v_{\Eb}(z) = \frac{v_E(f)}{\gcd\{m,v_E(f)\}}$, so $k_{E,\Eb}$ is as desired.
		
		We now proceed to show the result. Let $E \in \CC_\Sigma$ be an $m$-divisor, and $\Eb \in \Cb$ such that $q\pi(\Eb) = E$. Note that
		\begin{equation} \label{C-sigma}
			p\hb(\Eb) = ph_mn\pi(\Eb) = hq\pi(\Eb) = h(E),
		\end{equation}
		so the fact that $E \in \CC_\Sigma$ implies that $\Eb \in \CC_{p^{-1}(\Sigma)}$. Also, $v_E(f)$ divides $m$, so again Proposition \ref{vz}(2) implies that
		\[v_{\Eb}(z) = \frac{v_E(f)}{\gcd\{m,v_E(f)\}} = 1,\]
		i.e. $\Eb$ is a $1$-divisor.
		
		We have that
		\begin{align*}
			p_\infty(\overline{\X_{1,\Et}}) & = \overline{p_\infty(\X_{1,\Et})} = \overline{p_\infty\hb_\infty(\X_1(\Yb,\Eb))} = \overline{p_\infty(h_m)_\infty n_\infty\pi_\infty(\X_1(\Yb,\Eb))} = \\
			& = \overline{h_\infty q_\infty \pi_\infty(\X_1(\Yb,\Eb))},
		\end{align*}
		so it is enough to check that
		\[
		\overline{q_\infty \pi_\infty(\X_1(\Yb,\Eb))} = \overline{\X_{\frac{m}{v_E(f)}}(Y,E)}.
		\]
		Let $\etab$ be the generic point of $\X_1(\Yb,\Eb)$. By the claim at the beginning of the proof, we have that
		\[
		q_\infty \pi_\infty(\etab) \cdot E = \etab \cdot \pi^{-1}q^{-1}(E) = \etab \cdot \sum_{\Eb' \in \Cb} k_{E,\Eb'}\Eb'= \frac{m}{v_E(f)} (\etab \cdot \Eb) = \frac{m}{v_E(f)}.
		\]
		
		Conversely, let $\eta$ be the generic point of $\X_{\frac{m}{v_E(f)}}(Y,E)$. Lemma \ref{p_infty}\ref{p_infty1} and the valuative criterion of properness imply that there exists $\etab' \in \L_\infty(\Yb/k)$ such that $q_\infty \pi_\infty(\etab') = \eta$. Note that $\eta(0)$ is the generic point of $E$, so if we denote $\Eb' \coloneqq \overline{\{\etab'(0)\}}$, we have that $q\pi(\Eb') = E$. Thus, there exists $\zeta \in \mu_m$ such that $\zeta \cdot \Eb' = \Eb$. Denoting $\etab \coloneqq \zeta_\infty(\etab')$, we have that
		\[q_\infty \pi_\infty(\etab) = q_\infty \pi_\infty\zeta_\infty(\etab') = q_\infty\zeta_\infty \pi_\infty(\etab') = q_\infty\pi_\infty(\etab') = \eta,\]
		and $\etab(0)$ is the generic point of $\Eb$. Hence
		\begin{align*}
			\frac{m}{v_E(f)} = \eta \cdot E = \etab \cdot \pi^{-1}q^{-1}(E) = \etab \cdot \sum_{\Eb' \in \Cb} k_{E,\Eb'}\Eb'= \frac{m}{v_E(f)} (\etab \cdot \Eb),
		\end{align*}
		so $\etab \cdot \Eb = 1$.
	\end{proof}
	
	\begin{lemma} \label{translation'}
		Let $\Eb \in \Cb_{p^{-1}(\Sigma)}$ be a 1-divisor such that $\overline{\X_{1,\Eb}}$ is an irreducible component of $\X_1$. Then $E \coloneqq q\pi(\Eb)$ is in $\CC_\Sigma$, it is an $m$-divisor, and
		\[p_\infty(\overline{\X_{1,\Eb}}) = \overline{\X_{m,E}}.\]
	\end{lemma}
	\begin{proof}
		By (\ref{C-sigma}), we have that $\Eb \in \CC_{p^{-1}(\Sigma)}$. Proposition \ref{vz}(2) and the fact that $\Eb$ is a 1-divisor imply that
		\[1 = v_{\Eb}(z) = \frac{v_E(f)}{\gcd\{m,v_E(f)\}},\]
		so $v_E(f)$ divides $m$, i.e. $E$ is an $m$-divisor.
		
		Arguing as in the proof of Lemma \ref{translation}, we have that
		\[
		p_\infty(\overline{\X_{1,\Eb}}) \subseteq \overline{\X_{m,E}}.
		\]
		By hypothesis and Lemma \ref{p_infty}\ref{p_infty3}, the former is an irreducible component of $\X_m$. The latter is irreducible, so equality follows.
	\end{proof}
	
	The following shows that solving the embedded Nash problem for $\X_1$ implies solving the embedded Nash problem for $\X_m$.
	
	\begin{theorem} \label{main1}
		\begin{enumerate}
			\item Let $E$ and $E'$ be two $m$-divisors in $\CC_\Sigma$, and let $\Eb$ and $\Eb'$ be two divisors in $\Cb$ such that $q\pi(\Eb) = E$ and $q\pi(\Eb') = E'$. Then $\Eb$ and $\Eb'$ are 1-divisors in $\CC_{p^{-1}(\Sigma)}$, and $\X_{m,E}$ is contained in $\overline{\X_{m,E'}}$ if and only if $\X_{1,\Eb}$ is contained in $\overline{\X_{1,\zeta \cdot \Eb'}}$ for some $\zeta \in \mu_m$.
			\item If $\Eb$ is a 1-divisor in $\CC_{p^{-1}(\Sigma)}$ such that $\overline{\X_{1,\Eb}}$ is an irreducible component of $\X_1$, then $q\pi(\Eb)$ is an $m$-divisor on $\CC_\Sigma$, and the set of irreducible components of $\X_m$ is
			\[
			\left\{\overline{\X_{m,q\pi(\Eb)}}\ \right\}_{\Eb},
			\]
			where $\Eb$ runs through the set of such divisors.
		\end{enumerate}
	\end{theorem}
	\begin{proof}
		(1) follows from Lemma \ref{p_infty}\ref{p_infty5}\ref{p_infty3}. Similarly, (2) follows from \ref{p_infty}\ref{p_infty3}\ref{p_infty7} and Lemma \ref{translation'}.
	\end{proof}
	
	When $\Sigma = V(f)_\sing$ and $V(f)$ contains the singular points of $X$, we will connect the embedded Nash problem to the classical Nash problem. For every $\Eb \in \Cb_{p^{-1}(V(f)_\sing)}$, we will denote by $N_{\Eb}$ the closure in the arc space of $\hb_\infty(\tau_0^{-1}(\Eb))$. Note that by Proposition \ref{singularities}, $N_{\Eb}$ is a closed irreducible subset contained in the Nash space of $X_{f,m}$.
	
	\begin{lemma} \label{open}
		If $V(f)$ contains the singular points of $X$, then $\X_1(X_{f,m},z,V(f)_\sing)$ is an open subset of the Nash space of $X_{f,m}$.
	\end{lemma}
	\begin{proof}
		If $m > 1$, this is a consequence of Proposition \ref{singularities}. If $m=1$, let $\gamma \in \X_1(X,f,V(f)_\sing)$, and assume by contradiction that $\gamma(0)$ is not a singular point of $X$. It follows that $f_{\gamma(0)} \in \m^2$, where $\m$ is the maximal ideal of $\O_{X,\gamma(0)}$. However, this implies that $\gamma \cdot V(f) > 1$ and we get a contradiction.
	\end{proof}
	
	\begin{theorem} \label{main2}
		Suppose that $V(f)$ contains the singular points of $X$.
		\begin{enumerate}
			\item Let $E$ and $E'$ be two $m$-divisors in $\CC_{V(f)_\sing}$, and let $\Eb$ and $\Eb'$ be two divisors in $\Cb$ such that $q\pi(\Eb) = E$ and $q\pi(\Eb') = E'$. Then $\Eb$ and $\Eb'$ are 1-divisors in $\CC_{p^{-1}(V(f)_\sing)}$, and $\X_{m,E}$ is contained in $\overline{\X_{m,E'}}$ if and only if $N_{\Eb}$ is contained in $N_{\zeta \cdot \Eb'}$ for some $\zeta \in \mu_m$.
			\item If $\Eb$ is a 1-divisor in $\CC_{p^{-1}(V(f)_\sing)}$ such that $N_{\Eb}$ is an irreducible component of the Nash space of $X_{f,m}$, then $q\pi(\Eb)$ is an $m$-divisor on $\CC_{V(f)_\sing}$, and the set of irreducible components of $\X_m(X,f,V(f)_\sing)$ is
			\[
			\left\{\overline{\X_{m,q\pi(\Eb)}}\ \right\}_{\Eb},
			\]
			where $\Eb$ runs through the set of such divisors.
		\end{enumerate}
	\end{theorem}
	\begin{proof}
		On one hand, if $\Eb \in \Cb_{p^{-1}(V(f)_\sing)}$ is a 1-divisor, then $N_{\Eb} \cap \X_1 = \overline{\X_{1,\Eb}}$. On the other hand, $\X_1(X_{f,m},z,p^{-1}(V(f)_\sing))$ is an open subset of the Nash space of $X_{f,m}$ by Lemma \ref{open}.
		
		Now the results follow from Theorem \ref{main1}.
	\end{proof}
	
	\section{Applications}
	
	\noindent
	In this section we fix a field $k$, a reduced separated $k$-scheme of finite type $X$, a function $f \in \O(X)$ which is invertible as a meromorphic function, and a positive integer $m$. Suppose that $V(f)$ contains the singular points of $X$.
	
	\subsection{Cycloterminal valuations}
	
	In view of Theorem \ref{main2}, one would like to apply results of the classical Nash problem to obtain new results about the embedded Nash problem. The best result so far is the following theorem by de Fernex and Docampo:
	
	\begin{definition}
		A \textbf{minimal model} of $X$ is a proper birational morphism $Y \to X$ such that $Y$ has terminal singularities and $K_Y$ is relatively nef over $X$.
	\end{definition}
	
	\begin{remark}
		The existence of minimal models of $X$ was established by Birkar et al. in \cite{BCHM10} when $k$ is algebraically closed of characteristic zero and $X$ is normal and quasiprojective.
	\end{remark}
	
	\begin{definition}[\cite{dFD16}]
		We say that a divisorial valuation $v$ on $X$ is \textbf{terminal} if there exists a divisor $(Y,E,h)$ over $X$ such that $h: Y \to X$ is a minimal model of $X$ and $v = v_{(Y,E,h)}$.
	\end{definition}
	
	\begin{theorem}[{\cite[Theorem 1.1]{dFD16}}] \label{dFD}
		If $k$ is uncountable, algebraically closed and of characteristic zero, then every terminal valuation is a Nash valuation.
	\end{theorem}
	
	This motivates us to consider a new family of $m$-valuations:
	
	\begin{definition}
		Suppose that the characteristic of $k$ does not divide $m$, and that $k$ contains all $m$-th roots of unity. We say that a valuation $v$ on $X$ is \textbf{$m$-cycloterminal} with respect to $(X,f)$ if it is an $m$-valuation of $(X,V(f))$, its center is in $V(f)_\sing$, and the divisorial valuation $w$ on $X_{f,m}$ such that $v = w \circ p^\flat$ is a terminal valuation on $X_{f,m}$.
	\end{definition}
	
	\begin{theorem} \label{cycloterminal-are-contact}
		If $k$ is uncountable, algebraically closed and of characteristic zero, then an $m$-cycloterminal valuation of $(X,f)$ is an $m$-contact valuation of \linebreak[4]$(X,f,V(f)_\sing)$.
	\end{theorem}
	\begin{proof}
		It follows from Theorem \ref{main2}(ii) and Theorem \ref{dFD}.
	\end{proof}
	
	\begin{remark}
		Note that the characteristic-zero hypothesis has only been used in the application of Theorem \ref{dFD}.
	\end{remark}
	
	\begin{definition}
		Let $D$ be a $\Q$-divisor on $X$. A \textbf{dlt modification} of $(X,D)$ is a proper birational morphism $Y \to X$ such that, if we write $\Delta = h^{-1}_\ast D + \Exc h$, the pair $(Y,\Delta)$ is dlt and $K_Y+\Delta$ is relatively nef over $X$.
	\end{definition}
	
	\begin{remark}
		Building on \cite{BCHM10}, the existence of dlt modifications of $(X,D)$ was established by Odaka and Xu in \cite{OX12} when $k$ is algebraically closed of characteristic zero, $X$ is normal and quasiprojective, and $D$ is a boundary such that $K_X+D$ is $\Q$-Cartier.
	\end{remark}
	
	\begin{definition}[{\cite[Definition 1.12]{BdlB+24}}]
		Let $D$ be a $\Q$-divisor. We say that a divisorial valuation $v$ on $X$ is \textbf{dlt} if there exists a divisor $(Y,E,h)$ over $X$ such that $h: Y \to X$ is a dlt modification of $(X,D)$ and $v = nv_{(Y,E,h)}$  for some positive integer $n$.
	\end{definition}
	
	\begin{theorem} \label{dlt-are-cycloterminal}
		Assume that $k$ is algebraically closed of characteristic zero. Let $h: Y \to X$ be a dlt modification of $(X, V(f))$ such that:
		\begin{enumerate}[label=(\roman*)]
			\item the image of every exceptional divisor by $h$ is contained in $V(f)$,
			\item $v_E(f)$ divides $m$ for every $E \in \CC$.
		\end{enumerate}
		Then $v = \frac{m}{v_E(f)}v_E$ is an $m$-cycloterminal valuation of $(X,f)$ for every divisor $E \in \CC$ such that $h(E)$ is contained in $V(f)_\sing$.
	\end{theorem}
	
	\begin{proof}
		We write $g \coloneqq h^\flat(f)$, and denote by $\Ybb$ the normalization of $Y_{g,m}$. By Proposition \ref{lc-implies-canonical}, we know $\Ybb$ has canonical singularities. Moreover, by Proposition \ref{nef}, the canonical divisor of $\Ybb$ is relatively nef over $Y$. By \cite[\S 1.4]{BCHM10}, there exists a crepant proper birational morphism $Z \to \Ybb$ such that $Z$ has terminal singularities. It follows that the composition $Z \to X_{f,m}$ is a minimal model of $X_{f,m}$, so $v$ is an $m$-cycloterminal valuation of $(X,f)$.
	\end{proof}
	
	\begin{remark}
		Note that the characteristic-zero hypothesis has only been used in the existence of a terminalization of $\Ybb$.
	\end{remark}
	
	\begin{corollary} \label{dlt-are-contact}
		If $k$ is uncountable, algebraically closed and of characteristic zero, $V(f)$ contains the singular points of $X$, and $h: Y \to X$ is a dlt modification of $(X, V(f))$ satisfying conditions (i) and (ii) of Theorem \ref{dlt-are-cycloterminal}, then $v = \frac{m}{v_E(f)}v_E$ is an $m$-contact valuation of $(X,f,V(f)_\sing)$ for every divisor $E$ such that $h(E)$ is contained in $V(f)_\sing$.
	\end{corollary}
	\begin{proof}
		It is an immediate consequence of Theorem \ref{cycloterminal-are-contact} and Theorem \ref{dlt-are-cycloterminal}.
	\end{proof}
	
	\begin{remark}
		When $k = \C$, $X$ is smooth, and the divisor $V(f)$ is reduced, Budur et al. show in \cite[Theorem 1.13]{BdlB+24} that dlt $m$-valuations are contact $m$-valuations. Therefore, Corollary \ref{dlt-are-contact} generalizes this result to singular ambient spaces and nonreduced hypersurfaces provided that $m$ satisfies the divisibility condition (ii) of Theorem \ref{dlt-are-cycloterminal}. One would expect that Theorem \ref{dlt-are-cycloterminal} will remain true without this condition, but at this point this assertion remains unclear, particularly considering the examples in Remark \ref{not-canonical}(2) and Remark \ref{not-nef}.
	\end{remark}
	
	\subsection{The case of surfaces} \label{surfaces}
	
	%The classical Nash Problem for surfaces was solved by Fernández de Bobadilla and Pe Pereira in \cite{BP12}, so one can combine this result with Theorem \ref{main2} to solve the embedded Nash problem for surfaces. By combining algebro-geometric and topological methods, the problem had already been solved in \cite[Theorem 1.22]{BdlB+24} when $X = \A^2_\C$ and assuming that $f$ is reduced and unibranch. Our solution covers arbitrary ambient spaces, and its proof is purely algebraic.
	
	We now assume that $k$ is algebraically closed of characteristic zero and $X$ is a surface, i.e. it has pure dimension two.
	
	\begin{theorem}[{\cite[Main Theorem]{BP12}, cf. \cite[Corollary 1.2]{dFD16}}] \label{nash-surfaces}
		The set of Nash valuations of $X$ is the set of terminal valuations of $X$.
	\end{theorem}
	
	\begin{theorem} \label{sol-enp-surf}
		The set of $m$-contact valuations of $(X,f,V(f)_\sing)$ is the set of $m$-cycloterminal valuations of $(X,f)$.
	\end{theorem}
	\begin{proof}
		It is a combination of Theorem \ref{main2}(2) and Theorem \ref{nash-surfaces}.
	\end{proof}
	
	\begin{remark}
		Combining algebro-geometric and topological methods, the embedded Nash problem was solved by Budur et al. in \cite[Theorem 1.22]{BdlB+24} for $X = \A^2_\C$ and assuming that $f$ is reduced and unibranch. It was later on generalized to the multibranch case by de Lorenzo Poza and the author in \cite[Theorem 3.5]{dlBdL26}. The solution we present in this paper is purely algebraic and covers arbitrarily singular surfaces $X$.
	\end{remark}
	
	Theorem \ref{sol-enp-surf} solves the embedded Nash problem for surfaces. However, since the minimal model program for surfaces can be run effectively, we can algorithmically determine the $m$-cycloterminal valuations. Let $h: Y \to X$ be an $m$-separating embedded resolution of $(X,f,V(f)_\sing)$. We keep the notation of Section \ref{section-classical}, and we also introduce the following invariants. Namely, for each $E \in \CC$, we denote by $\delta_E$ the number of points in $E-E^\circ$. If $E$ is proper, we will also denote its genus by $g_E$. We also consider the Mumford space $\varphi: \Yt \to Y$ of $(Y,g)$.
	
	Consider the $\mu_m$-equivariant embedded resolution $\hb: \Yb \to X_{f,m}$ of \linebreak[4]$(X_{f,m},z,p^{-1}(V(f)_\sing))$ constructed in Section \ref{section-resolution}. To run the MMP for $X_{f,m}$, we need to compute the genera and self-intersections of the proper divisors of $\Cb$.
	
	We first note that for surfaces the divisibility obstructions of Corollary \ref{ns-div} can be refined:
	
	\begin{proposition}[{\cite[Corollary 2.33]{Nemethi00}}] \
		\begin{enumerate}
			\item Let $E, F \in \CC$ two different intersecting divisors and $S$ a point in $E \cap F$. Then $n_S = \gcd\{v_E(f),v_F(f)\}$.
			\item Let $E \in \CC$. Then $n_E$ divides
			\[\gcd\{v_F(f) \ | \ F \in \CC, E \cap F \neq \emptyset \}.\]
			Moreover, if $E$ is proper of genus zero, then equality holds.
		\end{enumerate}
	\end{proposition}
	\begin{proof}
		(1) is an immediate consequence of Proposition \ref{covers-normalization}. The first part of (2) is an immediate consequence of Corollary \ref{ns-div}. Now assume that $E$ is proper of genus zero, i.e. $E$ is isomorphic to $\P^1_k$. Consider the finite flat morphism $q: q^{-1}(E) \to E$, which is étale over $E^\circ$. As $\mu_{v_E(f)}$ acts transitively on the set of irreducible components of $q^{-1}(E)$, we only need to compute the stabilizer of the action at a component. 
		
		Let $\Et_0$ be a connected component of $q^{-1}(E)$, and denote by $G$ the stabilizer at $\Et_0$ of the $\mu_{v_E(f)}$-action. By restricting $q$, we have a finite flat morphism $\Et_0 \to E$ which is étale over $E^\circ$, and $G$ acts on $\Et_0$. Denote by $I$ the sum of all inertia groups of all elements in $\Et_0$. The cardinality of the inertia group at a point $\widetilde{x} \in q^{-1}(E \cap F)$ is the ramification index of $\widetilde{x}$, that is,
		\[\frac{v_E(f)}{\gcd\{v_E(f),v_F(f)\}}.\]
		Therefore, the cardinality of $I$ is the least common multiple of the set
		\[\left\{\frac{v_E(f)}{\gcd\{v_E(f),v_F(f)\}} \ \middle | \ F \in \CC-\{E\}, E \cap F \neq \emptyset\right\}.\]
		The quotient $\Et_0/I \to E$ is finite étale. By \cite[Theorem 20.114]{GWII}, the projective line over $k$ is simply connected, so $\Et_0/I \to E$ is an isomorphism. As $E$ is the quotient of $\Et_0/I$ by $G/I$, we conclude that $G = I$. Hence
		\begin{align*}
			n_E & = \frac{v_E(f)}{\# G} = \frac{v_E(f)}{\lcm\left\{\frac{v_E(f)}{\gcd\{v_E(f),v_F(f)\}} \ \middle | \ F \in \CC-\{E\}, E \cap F \neq \emptyset\right\}} = \\
			& = \gcd\{v_F(f) \ | \ F \in \CC, E \cap F \neq \emptyset \}.
		\end{align*}
	\end{proof}
	
	\begin{proposition}[{\cite[Theorem 3.7]{Nemethi00}}]
		Let $E \in \CC$ be proper. The genus of each connected component of $q^{-1}(E)$ is
		\[
		1+\frac{1}{\gcd\{n_E,m\}}\Biggl(\left(g_E+\frac{\delta_E}{2}-1\right)\gcd\{v_E,m\}-\frac{1}{2}\sum_{F \neq E} \#(E \cap F) \gcd\{v_E,v_F,m\}\Biggr),
		\]
		where $v_E$ and $v_F$ are abbreviations for $v_E(f)$ and $v_F(f)$, respectively.
	\end{proposition}
	\begin{proof}
		Consider the restriction $q: q^{-1}(E) \to E$, which we know it is étale of degree $\gcd\{v_E,m\}$ over $E^\circ$ by Proposition \ref{covers-normalization}. Moreover, $E-E^\circ$ consists of $\delta_E$ points, and again by Proposition \ref{covers-normalization}, over each of the points of $E \cap F$, there are $\gcd\{v_E,v_F,m\}$ points. Also, $q^{-1}(E^\circ)$ has $\gcd\{n_E,m\}$ connected components, so the genus of each of the connected components of $q^{-1}(E)$ follows from the Riemann-Hurwitz formula.
	\end{proof}
	
	Recall that by Corollary \ref{normalization-singularities}, the only singular points of $Y_{g,m}^{\norm}$ are the points lying over a point in $E \cap F$ for some different intersecting divisors $E, F \in \CC$. For surfaces, the usual desingularization algorithm for log regular log schemes can be nicely expressed using negative continued fractions, see \cite[Ch. 10]{CLS11}.
	
	More precisely, define the integers
%	\[
%	v_E' = \frac{v_E}{\gcd\{v_E,v_F,m\}}, \quad \quad v_F' = \frac{v_F}{\gcd\{v_E,v_F,m\}}, \quad \quad m' = \frac{m}{\gcd\{v_E,v_F,m\}},
%	\]
	\[a = \frac{m \gcd\{v_E,v_F,m\}}{\gcd\{v_E,m\}\gcd\{v_F,m\}},\]
	and $0 \leq b < a$ such that
	\[\frac{v_E}{\gcd\{v_E,m\}} \ b \equiv -\frac{v_F}{\gcd\{v_F,m\}} \ \mod a.\]
	In the terminology of \cite[\S10.1]{CLS11}, these are the parameters of the cone.
	
	If $b = 0$, then $Y_{g,m}^{\norm}$ is regular at the point. If $b \neq 0$, consider the negative continued fractions
	\[
	\frac{a}{b} = e_1-\cfrac{1}{e_2-\cfrac{1}{\ddots-\cfrac{1}{e_r}}}, \quad \quad e_1,\dots,e_r > 1.
	\]
	The log-blow up $\pi: \Yb \to Y_{g,m}^{\norm}$ replaces the point by a chain of proper prime divisors $\Eb = \Eb_0,\Eb_1,\dots,\Eb_r,\Eb_{r+1} = \Fb$ such that $\Eb_i$ has genus zero and $\Eb_i^2 = -e_i$ for every $1 \leq i \leq r$.
	
	To compute the valuations $v_{\Eb_i}(z)$, one uses the fact that $V(\hb^\flat(z)) \cdot \Eb_i = 0$. Indeed, denoting $E_0 = \Eb$ and $E_{r+1} = \Fb$, this gives us the following recurrence relation:
	\[v_{\Eb_{i-1}}(z)-e_iv_{\Eb_i}(z)+v_{\Eb_{i+1}}(z) = 0.\]
	We also have
	\[v_{E_1}(z) = \frac{1}{a}\left(\frac{v_F}{\gcd\{v_F,m\}}+\frac{v_E}{\gcd\{v_E,m\}} \ b\right).\]
	With this data, one computes the self-intersections of the remaining proper divisors.
	
	We will now show that when we run the MMP for surfaces, we just have to contract $(-1)$-curves until we obtain a minimal embedded resolution of $(X_{f,m},z,V(z)_\sing)$.
	
	\begin{lemma} \label{-1-curves}
		Let $Y \to X$ be a proper birational morphism with $Y$ regular. There is no $1$-divisor $E$ on $Y$ such that $E^2 = -1$ which meets more than one other component of $V(h^\flat(f))$.
	\end{lemma}
	\begin{proof}
		Arguing by contradiction suppose that such $E$ exists. Then:
		\begin{align*}
			0 & = V(f) \cdot E = \left(\sum_F v_F(f)F\right) \cdot E = v_E(f)E^2+\sum_{F \neq E} v_F(f)(F \cdot E) = \\
			& = -1+\sum_{F \neq E} v_F(f)(F \cdot E),
		\end{align*}
		i.e.
		\[\sum_{F \neq E} v_F(f)(F \cdot E) = 1.\]
		Therefore, there exists a unique component $F$ meeting $E$, against the assumption on the number of components $E$ meets.
	\end{proof}
	
	Using Castelnuovo's contraction criterion, one obtains the minimal embedded resolution $\hb^{\min}: \Yb^{\min} \to X_{f,m}$ of $(X_{f,m},z,V(z)_\sing)$. We will denote by $\Cb^{\min}$ the set of irreducible components of $V((\hb^{\min})^\flat(z))$. By minimal we mean that the $(-1)$-curves $E \in \Cb^{\min}$ satisfy $\delta_E \geq 3$. We write $\rho: \Yb \to \Yb^{\min}$ for the sequence of contractions, so $h = \hb^{\min} \circ \rho$.
	
	\begin{theorem} \label{cycloterminal-min}
		The set of irreducible components of $\X_m(X,f,V(f)_\sing)$ is
		\[\left\{\overline{\X_{m,q\pi(\Eb)}}\right\}_{\Eb},\]
		where $\Eb$ runs through the 1-divisors in $\Cb$ such that $\rho(\Eb)$ is not a point.
	\end{theorem}
	\begin{proof}
		The minimality of $\hb^{\min}$ means that every $(-1)$-curve $E$ has $\delta_E \geq 3$.
		
		We produce a sequence of contractions until we obtain the minimal resolution of $X_{f,m}$. At every step, the $(-1)$-curves will always meet more than one divisor, so by Lemma \ref{-1-curves}, no 1-divisor will be contracted in the process.
	\end{proof}
	
	\subsubsection{Are irreducible components of contact loci of surfaces disjoint?}
	Budur et al. show in \cite[Theorem 1.22]{BdlB+24} that if $X$ is a smooth surface over $\C$ and $f$ defines a unibranch isolated singularity, then the irreducible components of the $m$-contact locus of $(X,f,V(f)_\sing)$ are disjoint. This fact was essential in the proof of the arc-Floer conjecture for plane curve singularities by de Lorenzo Poza and the author in \cite{dlBdL26}. When $X$ and $f$ are arbitrary, this is still not known, but the question can be approached from the point of view of the classical Nash problem.
	
	\begin{conjecture} \label{conj}
		Let $h: Y \to X$ be the minimal resolution of $X$. Let $E$ and $F$ be two different irreducible components of $h^{-1}(X_\sing)$. Then $h_\infty(\X_1(Y,E) \cap \tau_0^{-1}(E^\circ))$ and $\overline{h_\infty(\X_1(Y,F))}$ are disjoint.
	\end{conjecture}
	
	\begin{remark}
		The classical Nash problem for surfaces consists in showing that given two divisors $E$ and $F$ as above, $h_\infty(\X_1(Y,E))$ is not contained in $\overline{h_\infty(\X_1(Y,F))}$. As the generic point of $\overline{h_\infty(\X_1(Y,E))}$ is an arc in $h_\infty(\X_1(Y,E) \cap \tau_0^{-1}(E^\circ))$, Conjecture \ref{conj} is a strong version of the classical Nash problem for surfaces.
	\end{remark}
	
	\begin{theorem}
		If $X_{f,m}$ satisfies Conjecture \ref{conj}, then the irreducible components of $\X_m(X,f,V(f)_\sing)$ are disjoint.
	\end{theorem}
	\begin{proof}
		We first claim that it suffices to treat the case of $m=1$. Arguing by contradiction, suppose there exist two different intersecting irreducible components $C_1$ and $C_2$ of $\X_m$. By Lemma \ref{p_infty}\ref{p_infty7}, there exist irreducible components $C_1'$ and $C_2'$ of $\X_1$ such that $p_\infty(C_1') = C_1$ and $p_\infty(C_2') = C_2$. The fact that $C_1$ and $C_2$ intersect implies that there exists $\zeta \in \mu_m$ such that $C_1'$ and $\zeta \cdot C_2'$ intersect. Moreover, $C_1'$ and $\zeta \cdot C_2'$ are different subsets of $\X_1$ because so are $C_1$ and $C_2$. Therefore, from now on we will restrict to the case $m=1$.
		
		Let $h: Y \to X$ be a minimal embedded resolution of $(X,f,V(f)_\sing)$, i.e. every $(-1)$-curve $E$ in $\CC$ satisfies $\delta_E \geq 3$. Let $h^{\min}: Y^{\min} \to X$ be the minimal resolution of $X$ and $\rho: Y \to Y^{\min}$ the sequence of contractions of $(-1)$-divisors such that $h = \rho \circ h^{\min}$. By Lemma \ref{-1-curves}, no 1-divisor is contracted in the process. Let $C$ and $C'$ be two irreducible components of $\X_1(X,f,V(f)_\sing)$ and $\gamma \in C \cap C'$. There exists a unique $\gt \in \L_\infty(Y^{\min}/k)$ such that $h^{\min}_\infty(\gt) = \gamma$. As $\gamma$ is in the 1-contact locus of $(X,f,V(f)_\sing)$ there exists a unique divisor $E$ such that $\gt(0) \in E^\circ$. On the other hand, $\X_1(X,f,V(f)_\sing)$ is an open subset of the Nash space of $X$ by Lemma \ref{open}, so the closures of $C$ and $C'$ in $\L_\infty(X/k)$ are of the form $\overline{h_\infty(\X_1(Y,F))}$ and $\overline{h_\infty(\X_1(Y,F'))}$ for some divisors $F$ and $F'$. As $X$ satisfies Conjecture \ref{conj}, we conclude that $F = E = F'$, and hence $C = C'$.
	\end{proof}

%	\begin{lemma} \label{m-sep}
%		We keep the same notation as in Proposition \ref{resol-a2}. If $a + b > m$, then $N_r > 1$ for every $r=1,\dots,s$.
%	\end{lemma}
%	\begin{proof}
%		We first observe that if $N_{r-1} < N_r$, then $N_r < N_{r+1}$. Indeed, if $N_{r-1} < N_r$, equation \eqref{ei} implies that
%		\[
%		N_{r+1} = e_rN_r-N_{r-1} > 2N_r-N_r = N_r.
%		\]
%		A similar argument shows that if $N_r > N_{r+1}$, then $N_{r-1} > N_r$. Altogether, we conclude that either we have
%		\[
%		N_0 \leq N_1 \leq \dots \leq N_s \leq N_{s+1},
%		\]
%		or
%		\[
%		N_0 \geq N_1 \geq \dots \geq N_s \geq N_{s+1}.
%		\]
%		Recall that $N_0 = \frac{a}{\gcd\{m,a\}}$ and $N_{s+1} = \frac{b}{\gcd\{m,b\}}$, so if nor $a$ nor $b$ divide $m$, then $N_r > 1$ for every $r$.
%		
%		Therefore, it only remains to consider the case in which one of them, say $a$, divides $m$. Using \eqref{lambda}, we have that
%		\[
%		N_1 = \frac{1}{m}\left(\lambda a + ab\right) \geq \frac{a+b}{m} > 1 = N_0.
%		\]
%		Arguing as before, we conclude that $N_{s+1} > N_s > \dots > N_1 > N_0 = 1$, as desired. 
%	\end{proof}

	\subsubsection{Examples}

	We conclude the paper by solving some embedded Nash problems to illustrate the theory. We keep the notation used up to now. Moreover, when the dual graph of a snc divisor is given, we will denote each vertex by the divisor $E$ representing it, and will decorate it with $(v_E(f))$. If $E$ is moreover proper, we will decorate it with $(v_E(f)), -E^2, [g_E]$. If the genus is zero, we will omit it from the notation.
	
	\begin{example}
		$X=\A^2_\C$, $f(x,y)=y^2-x^3$, $\Sigma = V(f)_\sing = \{o\} $, $m=6$.
	
		Consider the minimal resolution $h: Y \to \A^2_\C$ of $(\A^2_\C,f,o)$. The dual graph of the divisor $V(g)$ is
	% https://q.uiver.app/#q=WzAsOCxbMSwwLCJFXzEiXSxbMSwxLCJFXzMiXSxbMSwyLCJFXzIiXSxbMiwxLCJFXzAiXSxbMCwwLCIoMiksLTMiXSxbMCwxLCIoNiksLTEiXSxbMCwyLCIoMyksLTIiXSxbMywxLCIoMSkiXSxbMCwxLCIiLDAseyJzdHlsZSI6eyJoZWFkIjp7Im5hbWUiOiJub25lIn19fV0sWzEsMiwiIiwwLHsic3R5bGUiOnsiaGVhZCI6eyJuYW1lIjoibm9uZSJ9fX1dLFsxLDMsIiIsMCx7InN0eWxlIjp7ImhlYWQiOnsibmFtZSI6Im5vbmUifX19XSxbMCw0LCIiLDIseyJzdHlsZSI6eyJib2R5Ijp7Im5hbWUiOiJkb3R0ZWQifX19XSxbMSw1LCIiLDIseyJzdHlsZSI6eyJib2R5Ijp7Im5hbWUiOiJkb3R0ZWQifX19XSxbMiw2LCIiLDAseyJzdHlsZSI6eyJib2R5Ijp7Im5hbWUiOiJkb3R0ZWQifX19XSxbMyw3LCIiLDAseyJzdHlsZSI6eyJib2R5Ijp7Im5hbWUiOiJkb3R0ZWQifX19XV0=
	\[\begin{tikzcd}
		{(2),-3} & {E_1} \\
		{(6),-1} & {E_3} & {E_0} & {(1)} \\
		{(3),-2} & {E_2}
		\arrow[dotted, from=1-2, to=1-1]
		\arrow[no head, from=1-2, to=2-2]
		\arrow[dotted, from=2-2, to=2-1]
		\arrow[no head, from=2-2, to=2-3]
		\arrow[no head, from=2-2, to=3-2]
		\arrow[dotted, from=2-3, to=2-4]
		\arrow[dotted, from=3-2, to=3-1]
	\end{tikzcd}\]
	It is already 6-separating, and it induces a resolution $\hb: \Yb \to X_{f,6}$ of $(X_{f,6},z,(o,0))$. The dual graph of $V(h^\flat(z))$ is
	% https://q.uiver.app/#q=WzAsMTMsWzAsMCwiXFxFYl4xXzEiXSxbMSwxLCJcXEViXzMiXSxbMiwwLCJcXEViXzFeMiJdLFsyLDEsIlxcRWJfMCJdLFswLDIsIlxcRWJfMl4xIl0sWzEsMiwiXFxFYl8yXjIiXSxbMiwyLCJcXEViXzJeMyJdLFswLDMsIigxKSwtMSJdLFsxLDMsIigxKSwtMSJdLFsyLDMsIigxKSwtMSJdLFswLDEsIigxKSwtNixbMV0iXSxbMywxLCIoMSkiXSxbMSwwLCIoMSksLTEiXSxbMCwxLCIiLDAseyJzdHlsZSI6eyJoZWFkIjp7Im5hbWUiOiJub25lIn19fV0sWzIsMSwiIiwyLHsic3R5bGUiOnsiaGVhZCI6eyJuYW1lIjoibm9uZSJ9fX1dLFsxLDMsIiIsMCx7InN0eWxlIjp7ImhlYWQiOnsibmFtZSI6Im5vbmUifX19XSxbMSw0LCIiLDAseyJzdHlsZSI6eyJoZWFkIjp7Im5hbWUiOiJub25lIn19fV0sWzEsNSwiIiwwLHsic3R5bGUiOnsiaGVhZCI6eyJuYW1lIjoibm9uZSJ9fX1dLFsxLDYsIiIsMCx7InN0eWxlIjp7ImhlYWQiOnsibmFtZSI6Im5vbmUifX19XSxbMSwxMCwiIiwwLHsic3R5bGUiOnsiYm9keSI6eyJuYW1lIjoiZG90dGVkIn19fV0sWzMsMTEsIiIsMCx7InN0eWxlIjp7ImJvZHkiOnsibmFtZSI6ImRvdHRlZCJ9fX1dLFs2LDksIiIsMCx7InN0eWxlIjp7ImJvZHkiOnsibmFtZSI6ImRvdHRlZCJ9fX1dLFs1LDgsIiIsMCx7InN0eWxlIjp7ImJvZHkiOnsibmFtZSI6ImRvdHRlZCJ9fX1dLFs0LDcsIiIsMCx7InN0eWxlIjp7ImJvZHkiOnsibmFtZSI6ImRvdHRlZCJ9fX1dLFswLDEyLCIiLDIseyJzdHlsZSI6eyJib2R5Ijp7Im5hbWUiOiJkb3R0ZWQifX19XSxbMiwxMiwiIiwwLHsic3R5bGUiOnsiYm9keSI6eyJuYW1lIjoiZG90dGVkIn19fV1d
	\[\begin{tikzcd}
		{\Eb^1_1} & {(1),-1} & {\Eb_1^2} & \\
		{(1),-6,[1]} & {\Eb_3} & {\Eb_0} & {(1)} \\
		{\Eb_2^1} & {\Eb_2^2} & {\Eb_2^3} \\
		{(1),-1} & {(1),-1} & {(1),-1}
		\arrow[dotted, from=1-1, to=1-2]
		\arrow[no head, from=1-1, to=2-2]
		\arrow[dotted, from=1-3, to=1-2]
		\arrow[no head, from=1-3, to=2-2]
		\arrow[dotted, from=2-2, to=2-1]
		\arrow[no head, from=2-2, to=2-3]
		\arrow[no head, from=2-2, to=3-1]
		\arrow[no head, from=2-2, to=3-2]
		\arrow[no head, from=2-2, to=3-3]
		\arrow[dotted, from=2-3, to=2-4]
		\arrow[dotted, from=3-1, to=4-1]
		\arrow[dotted, from=3-2, to=4-2]
		\arrow[dotted, from=3-3, to=4-3]
	\end{tikzcd}\]
	We take the minimal embedded resolution $\hb^{\min}: \Yb^{\min} \to X_{f,6}$ of $(X_{f,6},z,(o,0))$. The dual graph of $V((\hb^{\min})^\flat(z))$ is
	% https://q.uiver.app/#q=WzAsNCxbMCwwLCJcXEViXzMiXSxbMSwwLCJcXEViXzAiXSxbMCwxLCIoMSksLTEsWzFdIl0sWzEsMSwiKDEpIl0sWzAsMSwiIiwwLHsic3R5bGUiOnsiaGVhZCI6eyJuYW1lIjoibm9uZSJ9fX1dLFswLDIsIiIsMix7InN0eWxlIjp7ImJvZHkiOnsibmFtZSI6ImRvdHRlZCJ9fX1dLFsxLDMsIiIsMCx7InN0eWxlIjp7ImJvZHkiOnsibmFtZSI6ImRvdHRlZCJ9fX1dXQ==
	\[\begin{tikzcd}
		{\Eb_3} & {\Eb_0} \\
		{(1),-1,[1]} & {(1)}
		\arrow[no head, from=1-1, to=1-2]
		\arrow[dotted, from=1-1, to=2-1]
		\arrow[dotted, from=1-2, to=2-2]
	\end{tikzcd}\]
	By Theorem \ref{cycloterminal-min}, $\X_6$ is irreducible and $\X_6 = \overline{\X_{6,E_3}}$.
	
	The minimal resolution of $(X_{f,6},z,o)$ is also the minimal resolution of $X_{f,6}$. The Nash space of $X_{f,6}$ is irreducible and equal to $N_{\Eb_3}$.
	\end{example}
	
	\begin{example}
		$X=\A^2_\C$, $f(x,y) = y^2-x^3$, $\Sigma = V(f)$, $m=8$.
		
		Note that $\Sigma$ is not the singular locus of $V(f)$. Therefore, we solve the embedded Nash problem associated to $f'(x,y) \coloneqq (y^2-x^3)^2$, $\Sigma = V(f) = V(f')_\sing$ and $m' \coloneqq 16$.
		
		Consider the minimal resolution of $(\A^2_\C,f')$. It is not 16-separating, so we make further blow-ups to get a 16-separating resolution $h: Y \to \A^2_\C$. The dual graph of the divisor $V(g')$ is
		% https://q.uiver.app/#q=WzAsMTQsWzEsMCwiRV8xIl0sWzEsMSwiRV82Il0sWzEsMiwiRV8zIl0sWzEsMywiRV8yIl0sWzIsMiwiRV80Il0sWzMsMiwiRV81Il0sWzQsMiwiRV8wIl0sWzAsMCwiKDQpLC00Il0sWzAsMSwiKDE2KSwtMSJdLFswLDIsIigxMiksLTMiXSxbMCwzLCIoNiksLTIiXSxbMiwzLCIoMTQpLC0yIl0sWzMsMywiKDE2KSwtMSJdLFs0LDMsIigyKSJdLFswLDEsIiIsMCx7InN0eWxlIjp7ImhlYWQiOnsibmFtZSI6Im5vbmUifX19XSxbMSwyLCIiLDAseyJzdHlsZSI6eyJoZWFkIjp7Im5hbWUiOiJub25lIn19fV0sWzIsNCwiIiwwLHsic3R5bGUiOnsiaGVhZCI6eyJuYW1lIjoibm9uZSJ9fX1dLFs0LDUsIiIsMCx7InN0eWxlIjp7ImhlYWQiOnsibmFtZSI6Im5vbmUifX19XSxbNSw2LCIiLDAseyJzdHlsZSI6eyJoZWFkIjp7Im5hbWUiOiJub25lIn19fV0sWzAsNywiIiwyLHsic3R5bGUiOnsiYm9keSI6eyJuYW1lIjoiZG90dGVkIn19fV0sWzEsOCwiIiwyLHsic3R5bGUiOnsiYm9keSI6eyJuYW1lIjoiZG90dGVkIn19fV0sWzIsMywiIiwwLHsic3R5bGUiOnsiaGVhZCI6eyJuYW1lIjoibm9uZSJ9fX1dLFsyLDksIiIsMix7InN0eWxlIjp7ImJvZHkiOnsibmFtZSI6ImRvdHRlZCJ9fX1dLFszLDEwLCIiLDAseyJzdHlsZSI6eyJib2R5Ijp7Im5hbWUiOiJkb3R0ZWQifX19XSxbNCwxMSwiIiwwLHsic3R5bGUiOnsiYm9keSI6eyJuYW1lIjoiZG90dGVkIn19fV0sWzUsMTIsIiIsMCx7InN0eWxlIjp7ImJvZHkiOnsibmFtZSI6ImRvdHRlZCJ9fX1dLFs2LDEzLCIiLDAseyJzdHlsZSI6eyJib2R5Ijp7Im5hbWUiOiJkb3R0ZWQifX19XV0=
		\[\begin{tikzcd}
			{(4),-4} & {E_1} &&& \\
			{(16),-1} & {E_6} \\
			{(12),-3} & {E_3} & {E_4} & {E_5} & {E_0} \\
			{(6),-2} & {E_2} & {(14),-2} & {(16),-1} & {(2)}
			\arrow[dotted, from=1-2, to=1-1]
			\arrow[no head, from=1-2, to=2-2]
			\arrow[dotted, from=2-2, to=2-1]
			\arrow[no head, from=2-2, to=3-2]
			\arrow[dotted, from=3-2, to=3-1]
			\arrow[no head, from=3-2, to=3-3]
			\arrow[no head, from=3-2, to=4-2]
			\arrow[no head, from=3-3, to=3-4]
			\arrow[dotted, from=3-3, to=4-3]
			\arrow[no head, from=3-4, to=3-5]
			\arrow[dotted, from=3-4, to=4-4]
			\arrow[dotted, from=3-5, to=4-5]
			\arrow[dotted, from=4-2, to=4-1]
		\end{tikzcd}\]
		The resolution $h$ induces an embedded resolution $\hb: \Yb \to X_{f',16}$ of $(X_{f',16},z)$. The dual graph of $V(h^\flat(z))$ is disconnected, and it is the following:
		\[\begin{tikzcd}[column sep=3mm, row sep=8mm]
			{\Eb_1^1} & {(1),-1} & {\Eb^3_1} &&&&&& \\
			{\Eb_6^1} & {(1),-4} & {\Eb_6^3} \\
			{(3),-3} & {\Eb_3^1} & {\Eb_{3,4}^1} & {\Eb_{3,4}^3} & {\Eb_{3,4}^5} & {\Eb_4^1} & {\Eb_5^1} & {\Eb_0^1} & {(1)} \\
			{(3),-2} & {\Eb_{2,3}^5} & {(4),-2} & {(5),-2} & {(6),-2} & {(7),-1} & {(1),-8} \\
			{(3),-2} & {\Eb_{2,3}^3} \\
			{(3),-2} & {\Eb_{2,3}^1} \\
			{(3),-1} & {\Eb_2^1}
			\arrow[dotted, from=1-1, to=1-2]
			\arrow[dotted, from=1-3, to=1-2]
			\arrow[no head, from=2-1, to=1-1]
			\arrow[dotted, from=2-1, to=2-2]
			\arrow[no head, from=2-1, to=3-2]
			\arrow[no head, from=2-3, to=1-3]
			\arrow[dotted, from=2-3, to=2-2]
			\arrow[no head, from=3-2, to=2-3]
			\arrow[dotted, from=3-2, to=3-1]
			\arrow[no head, from=3-2, to=3-3]
			\arrow[no head, from=3-2, to=4-2]
			\arrow[no head, from=3-3, to=3-4]
			\arrow[dotted, from=3-3, to=4-3]
			\arrow[no head, from=3-4, to=3-5]
			\arrow[dotted, from=3-4, to=4-4]
			\arrow[no head, from=3-5, to=3-6]
			\arrow[dotted, from=3-5, to=4-5]
			\arrow[no head, from=3-6, to=3-7]
			\arrow[dotted, from=3-6, to=4-6]
			\arrow[no head, from=3-7, to=3-8]
			\arrow[dotted, from=3-7, to=4-7]
			\arrow[dotted, from=3-8, to=3-9]
			\arrow[dotted, from=4-2, to=4-1]
			\arrow[no head, from=4-2, to=5-2]
			\arrow[dotted, from=5-2, to=5-1]
			\arrow[no head, from=5-2, to=6-2]
			\arrow[dotted, from=6-2, to=6-1]
			\arrow[no head, from=6-2, to=7-2]
			\arrow[dotted, from=7-2, to=7-1]
		\end{tikzcd}\] \\
		\[\begin{tikzcd}[column sep=3mm, row sep=8mm]
			{\Eb_1^2} & {(1),-1} & {\Eb^4_1} &&&&&& \\
			{\Eb_6^2} & {(1),-4} & {\Eb_6^4} \\
			{(3),-3} & {\Eb_3^2} & {\Eb_{3,4}^2} & {\Eb_{3,4}^4} & {\Eb_{3,4}^6} & {\Eb_4^2} & {\Eb_5^2} & {\Eb_0^2} & {(1)} \\
			{(3),-2} & {\Eb_{2,3}^6} & {(4),-2} & {(5),-2} & {(6),-2} & {(7),-1} & {(1),-8} \\
			{(3),-2} & {\Eb_{2,3}^4} \\
			{(3),-2} & {\Eb_{2,3}^2} \\
			{(3),-1} & {\Eb_2^2}
			\arrow[dotted, from=1-1, to=1-2]
			\arrow[dotted, from=1-3, to=1-2]
			\arrow[no head, from=2-1, to=1-1]
			\arrow[dotted, from=2-1, to=2-2]
			\arrow[no head, from=2-1, to=3-2]
			\arrow[no head, from=2-3, to=1-3]
			\arrow[dotted, from=2-3, to=2-2]
			\arrow[no head, from=3-2, to=2-3]
			\arrow[dotted, from=3-2, to=3-1]
			\arrow[no head, from=3-2, to=3-3]
			\arrow[no head, from=3-2, to=4-2]
			\arrow[no head, from=3-3, to=3-4]
			\arrow[dotted, from=3-3, to=4-3]
			\arrow[no head, from=3-4, to=3-5]
			\arrow[dotted, from=3-4, to=4-4]
			\arrow[no head, from=3-5, to=3-6]
			\arrow[dotted, from=3-5, to=4-5]
			\arrow[no head, from=3-6, to=3-7]
			\arrow[dotted, from=3-6, to=4-6]
			\arrow[no head, from=3-7, to=3-8]
			\arrow[dotted, from=3-7, to=4-7]
			\arrow[dotted, from=3-8, to=3-9]
			\arrow[dotted, from=4-2, to=4-1]
			\arrow[no head, from=4-2, to=5-2]
			\arrow[dotted, from=5-2, to=5-1]
			\arrow[no head, from=5-2, to=6-2]
			\arrow[dotted, from=6-2, to=6-1]
			\arrow[no head, from=6-2, to=7-2]
			\arrow[dotted, from=7-2, to=7-1]
		\end{tikzcd}\]
		We take the minimal embedded resolution $\hb^{\min}: \Yb^{\min} \to X_{f',16}$ of $(X_{f',16},z)$. The dual graph of $V((\hb^{\min})^\flat(z))$ is
		% https://q.uiver.app/#q=WzAsMTgsWzEsMSwiXFxFYl8zXjEiXSxbMCwwLCJcXEViXzZeMSJdLFsyLDAsIlxcRWJeM182Il0sWzIsMSwiXFxFYl81XjEiXSxbMywxLCJcXEViXzBeMSJdLFsxLDIsIig2KSwtMSJdLFsxLDAsIigyKSwtMyJdLFsyLDIsIigyKSwtNCJdLFszLDIsIigyKSJdLFs1LDAsIigyKSwtMyJdLFs2LDEsIlxcRWJfNV4yIl0sWzYsMCwiXFxFYl82XjQiXSxbNiwyLCIoMiksLTQiXSxbNywxLCJcXEViXjJfMCJdLFs3LDIsIigyKSJdLFs0LDAsIlxcRWJeMl82Il0sWzUsMSwiXFxFYl8zXjIiXSxbNSwyLCIoNiksLTEiXSxbMCwxLCIiLDAseyJzdHlsZSI6eyJoZWFkIjp7Im5hbWUiOiJub25lIn19fV0sWzAsMiwiIiwyLHsic3R5bGUiOnsiaGVhZCI6eyJuYW1lIjoibm9uZSJ9fX1dLFswLDMsIiIsMCx7InN0eWxlIjp7ImhlYWQiOnsibmFtZSI6Im5vbmUifX19XSxbMyw0LCIiLDAseyJzdHlsZSI6eyJoZWFkIjp7Im5hbWUiOiJub25lIn19fV0sWzAsNSwiIiwwLHsic3R5bGUiOnsiYm9keSI6eyJuYW1lIjoiZG90dGVkIn19fV0sWzEsNiwiIiwwLHsic3R5bGUiOnsiYm9keSI6eyJuYW1lIjoiZG90dGVkIn19fV0sWzIsNiwiIiwyLHsic3R5bGUiOnsiYm9keSI6eyJuYW1lIjoiZG90dGVkIn19fV0sWzMsNywiIiwyLHsic3R5bGUiOnsiYm9keSI6eyJuYW1lIjoiZG90dGVkIn19fV0sWzQsOCwiIiwwLHsic3R5bGUiOnsiYm9keSI6eyJuYW1lIjoiZG90dGVkIn19fV0sWzExLDksIiIsMCx7InN0eWxlIjp7ImJvZHkiOnsibmFtZSI6ImRvdHRlZCJ9fX1dLFsxMCwxMiwiIiwwLHsic3R5bGUiOnsiYm9keSI6eyJuYW1lIjoiZG90dGVkIn19fV0sWzEwLDEzLCIiLDAseyJzdHlsZSI6eyJoZWFkIjp7Im5hbWUiOiJub25lIn19fV0sWzEzLDE0LCIiLDAseyJzdHlsZSI6eyJib2R5Ijp7Im5hbWUiOiJkb3R0ZWQifX19XSxbMTUsOSwiIiwwLHsic3R5bGUiOnsiYm9keSI6eyJuYW1lIjoiZG90dGVkIn19fV0sWzE1LDE2LCIiLDIseyJzdHlsZSI6eyJoZWFkIjp7Im5hbWUiOiJub25lIn19fV0sWzExLDE2LCIiLDEseyJzdHlsZSI6eyJoZWFkIjp7Im5hbWUiOiJub25lIn19fV0sWzE2LDEwLCIiLDEseyJzdHlsZSI6eyJoZWFkIjp7Im5hbWUiOiJub25lIn19fV0sWzE2LDE3LCIiLDAseyJzdHlsZSI6eyJib2R5Ijp7Im5hbWUiOiJkb3R0ZWQifX19XV0=
		\[\begin{tikzcd}[column sep=3mm, row sep=8mm]
			{\Eb_6^1} & {(1),-3} & {\Eb^3_6} && {\Eb^2_6} & {(1),-3} & {\Eb_6^4} & \\
			& {\Eb_3^1} & {\Eb_5^1} & {\Eb_0^1} && {\Eb_3^2} & {\Eb_5^2} & {\Eb^2_0} \\
			& {(3),-1} & {(1),-4} & {(1)} && {(3),-1} & {(1),-4} & {(1)}
			\arrow[dotted, from=1-1, to=1-2]
			\arrow[dotted, from=1-3, to=1-2]
			\arrow[dotted, from=1-5, to=1-6]
			\arrow[no head, from=1-5, to=2-6]
			\arrow[dotted, from=1-7, to=1-6]
			\arrow[no head, from=1-7, to=2-6]
			\arrow[no head, from=2-2, to=1-1]
			\arrow[no head, from=2-2, to=1-3]
			\arrow[no head, from=2-2, to=2-3]
			\arrow[dotted, from=2-2, to=3-2]
			\arrow[no head, from=2-3, to=2-4]
			\arrow[dotted, from=2-3, to=3-3]
			\arrow[dotted, from=2-4, to=3-4]
			\arrow[no head, from=2-6, to=2-7]
			\arrow[dotted, from=2-6, to=3-6]
			\arrow[no head, from=2-7, to=2-8]
			\arrow[dotted, from=2-7, to=3-7]
			\arrow[dotted, from=2-8, to=3-8]
		\end{tikzcd}\]
		By Theorem \ref{cycloterminal-min}, the irreducible components of $\X_8$ are $\overline{\X_{8,E_0}}$, $\overline{\X_{8,E_5}}$ and $\overline{\X_{8,E_6}}$.
		
		The minimal embedded resolution of $(X_{f',16},z)$ is \emph{not} the minimal resolution of $X_{f',16}$. The minimal resolution of $X_{f',16}$ is obtained after contracting the divisors $\Eb_3^1$ and $\Eb_3^2$. As predicted by Lemma \ref{-1-curves}, these are not 1-divisors. The Nash space of $X_{f',16}$ has six irreducible components, given by $N_{\Eb^1_6}$, $N_{\Eb^2_6}$, $N_{\Eb^3_6}$, $N_{\Eb^4_6}$, $N_{\Eb_5^1}$ and $N_{\Eb_5^2}$.
	\end{example}
	
	\begin{example}
		$X = D_4 = (x^2y+xy^2+z^2 = 0)$, $f(x,y,z) = x^2+y$, $\Sigma = V(f)_\sing = \{o\}$, $m=1$.
		
		Consider the minimal resolution $h: Y \to X$ of $(X,f,o)$. The dual graph of the divisor $V(g)$ is
		% https://q.uiver.app/#q=WzAsMTIsWzEsMCwiRV8xIl0sWzIsMSwiRV8zIl0sWzEsMiwiRV8yIl0sWzMsMSwiRV80Il0sWzQsMCwiRV8wXjEiXSxbNCwyLCJFXzBeMiJdLFswLDAsIigxKSwtMiJdLFswLDIsIigxKSwtMiJdLFsyLDIsIigyKSwtMiJdLFszLDIsIigyKSwtMiJdLFs1LDAsIigxKSJdLFs1LDIsIigxKSJdLFswLDEsIiIsMCx7InN0eWxlIjp7ImhlYWQiOnsibmFtZSI6Im5vbmUifX19XSxbMiwxLCIiLDIseyJzdHlsZSI6eyJoZWFkIjp7Im5hbWUiOiJub25lIn19fV0sWzEsMywiIiwwLHsic3R5bGUiOnsiaGVhZCI6eyJuYW1lIjoibm9uZSJ9fX1dLFszLDQsIiIsMCx7InN0eWxlIjp7ImhlYWQiOnsibmFtZSI6Im5vbmUifX19XSxbMyw1LCIiLDAseyJzdHlsZSI6eyJoZWFkIjp7Im5hbWUiOiJub25lIn19fV0sWzAsNiwiIiwyLHsic3R5bGUiOnsiYm9keSI6eyJuYW1lIjoiZG90dGVkIn19fV0sWzIsNywiIiwwLHsic3R5bGUiOnsiYm9keSI6eyJuYW1lIjoiZG90dGVkIn19fV0sWzEsOCwiIiwwLHsic3R5bGUiOnsiYm9keSI6eyJuYW1lIjoiZG90dGVkIn19fV0sWzMsOSwiIiwwLHsic3R5bGUiOnsiYm9keSI6eyJuYW1lIjoiZG90dGVkIn19fV0sWzQsMTAsIiIsMCx7InN0eWxlIjp7ImJvZHkiOnsibmFtZSI6ImRvdHRlZCJ9fX1dLFs1LDExLCIiLDAseyJzdHlsZSI6eyJib2R5Ijp7Im5hbWUiOiJkb3R0ZWQifX19XV0=
		\[\begin{tikzcd}
			{(1),-2} & {E_1} &&& {E_0^1} & {(1)} \\
			&& {E_3} & {E_4} \\
			{(1),-2} & {E_2} & {(2),-2} & {(2),-2} & {E_0^2} & {(1)}
			\arrow[dotted, from=1-2, to=1-1]
			\arrow[no head, from=1-2, to=2-3]
			\arrow[dotted, from=1-5, to=1-6]
			\arrow[no head, from=2-3, to=2-4]
			\arrow[dotted, from=2-3, to=3-3]
			\arrow[no head, from=2-4, to=1-5]
			\arrow[dotted, from=2-4, to=3-4]
			\arrow[no head, from=2-4, to=3-5]
			\arrow[no head, from=3-2, to=2-3]
			\arrow[dotted, from=3-2, to=3-1]
			\arrow[dotted, from=3-5, to=3-6]
		\end{tikzcd}\]
		By Theorem \ref{cycloterminal-min}, the irreducible components of $\X_1$ are $\overline{\X_{1,E_1}}$ and $\overline{\X_{1,E_2}}$. One can check that these subsets are disjoint.
		
		The minimal embedded resolution of $(X,f,o)$ is also the minimal resolution of $X$. The Nash space of $X$ has four irreducible components, namely, $N_{E_1}$, $N_{E_2}$, $N_{E_3}$ and $N_{E_4}$.
	\end{example}
	
	\begin{example}
		$X = D_4 = (x^2y+xy^2+z^2 = 0)$, $f(x,y,z) = x^2+y$, $\Sigma = V(f)_\sing = \{o\}$, $m=2$.
		
		The minimal resolution of $(X,f,o)$ is 2-separating. The resolution $h$ induces an embedded resolution $\hb: \Yb \to X_{f,2}$ of $(X_{f,2},z,(o,0))$. The dual graph of $V(h^\flat(z))$ is
		% https://q.uiver.app/#q=WzAsMTIsWzEsMCwiXFxFYl8xIl0sWzIsMSwiXFxFYl8zIl0sWzEsMiwiXFxFYl8yIl0sWzMsMSwiXFxFYl80Il0sWzQsMCwiXFxFYl8wXjEiXSxbNCwyLCJcXEViXzBeMiJdLFswLDAsIigxKSwtMSJdLFswLDIsIigxKSwtMSJdLFsyLDIsIigxKSwtMyJdLFszLDIsIigxKSwtMyJdLFs1LDAsIigxKSJdLFs1LDIsIigxKSJdLFswLDEsIiIsMCx7InN0eWxlIjp7ImhlYWQiOnsibmFtZSI6Im5vbmUifX19XSxbMiwxLCIiLDIseyJzdHlsZSI6eyJoZWFkIjp7Im5hbWUiOiJub25lIn19fV0sWzEsMywiIiwwLHsic3R5bGUiOnsiaGVhZCI6eyJuYW1lIjoibm9uZSJ9fX1dLFszLDQsIiIsMCx7InN0eWxlIjp7ImhlYWQiOnsibmFtZSI6Im5vbmUifX19XSxbMyw1LCIiLDAseyJzdHlsZSI6eyJoZWFkIjp7Im5hbWUiOiJub25lIn19fV0sWzAsNiwiIiwyLHsic3R5bGUiOnsiYm9keSI6eyJuYW1lIjoiZG90dGVkIn19fV0sWzIsNywiIiwwLHsic3R5bGUiOnsiYm9keSI6eyJuYW1lIjoiZG90dGVkIn19fV0sWzEsOCwiIiwwLHsic3R5bGUiOnsiYm9keSI6eyJuYW1lIjoiZG90dGVkIn19fV0sWzMsOSwiIiwwLHsic3R5bGUiOnsiYm9keSI6eyJuYW1lIjoiZG90dGVkIn19fV0sWzQsMTAsIiIsMCx7InN0eWxlIjp7ImJvZHkiOnsibmFtZSI6ImRvdHRlZCJ9fX1dLFs1LDExLCIiLDAseyJzdHlsZSI6eyJib2R5Ijp7Im5hbWUiOiJkb3R0ZWQifX19XV0=
		\[\begin{tikzcd}
			{(1),-1} & {\Eb_1} &&& {\Eb_0^1} & {(1)} \\
			&& {\Eb_3} & {\Eb_4} \\
			{(1),-1} & {\Eb_2} & {(1),-3} & {(1),-3} & {\Eb_0^2} & {(1)}
			\arrow[dotted, from=1-2, to=1-1]
			\arrow[no head, from=1-2, to=2-3]
			\arrow[dotted, from=1-5, to=1-6]
			\arrow[no head, from=2-3, to=2-4]
			\arrow[dotted, from=2-3, to=3-3]
			\arrow[no head, from=2-4, to=1-5]
			\arrow[dotted, from=2-4, to=3-4]
			\arrow[no head, from=2-4, to=3-5]
			\arrow[no head, from=3-2, to=2-3]
			\arrow[dotted, from=3-2, to=3-1]
			\arrow[dotted, from=3-5, to=3-6]
		\end{tikzcd}\]
		We take the minimal embedded resolution $\hb^{\min}: \Yb^{\min} \to X_{f,2}$ of $(X_{f,2},z,(o,0))$. The dual graph of $V((\hb^{\min})^\flat(z))$ is
		% https://q.uiver.app/#q=WzAsNixbMSwxLCJcXEV0XzQiXSxbMiwwLCJcXEV0XzBeMSJdLFsyLDIsIlxcRXRfMF4yIl0sWzMsMCwiKDEpIl0sWzMsMiwiKDEpIl0sWzAsMSwiKDEpLC0yIl0sWzAsMSwiIiwwLHsic3R5bGUiOnsiaGVhZCI6eyJuYW1lIjoibm9uZSJ9fX1dLFswLDIsIiIsMCx7InN0eWxlIjp7ImhlYWQiOnsibmFtZSI6Im5vbmUifX19XSxbMSwzLCIiLDAseyJzdHlsZSI6eyJib2R5Ijp7Im5hbWUiOiJkb3R0ZWQifX19XSxbMiw0LCIiLDAseyJzdHlsZSI6eyJib2R5Ijp7Im5hbWUiOiJkb3R0ZWQifX19XSxbMCw1LCIiLDIseyJzdHlsZSI6eyJib2R5Ijp7Im5hbWUiOiJkb3R0ZWQifX19XV0=
		\[\begin{tikzcd}
			&& {\Et_0^1} & {(1)} \\
			{(1),-2} & {\Et_4} \\
			&& {\Et_0^2} & {(1)}
			\arrow[dotted, from=1-3, to=1-4]
			\arrow[no head, from=2-2, to=1-3]
			\arrow[dotted, from=2-2, to=2-1]
			\arrow[no head, from=2-2, to=3-3]
			\arrow[dotted, from=3-3, to=3-4]
		\end{tikzcd}\]
		By Theorem \ref{cycloterminal-min}, $\X_2$ is irreducible and $\X_2 = \overline{\X_{2,\Eb_4}}$.
		
		The minimal embedded resolution of $(X_{f,2},z)$ is also the minimal resolution of $X_{f,2}$. The Nash space of $X_{f,2}$ is irreducible, and equal to $N_{\Eb_4}$.
	\end{example}
	
	\bibliographystyle{plain}
	\bibliography{bibliography}
	
%	\textsc{\author{
%		%\vspace{3em}
%		\noindent
%		Javier de la Bodega\\
%		Department of Mathematics\\
%		Faculty of Science and Technology\\
%		Euskal Herriko Unibertsitatea\\
%		Barrio Sarriena, s/n\\
%		48940 Leioa (Bizkaia), Spain\\
%		\texttt{javier.delabodega@ehu.eus}
%	}}

%\begin{flushright}
%	\vspace{6em}
%	\textsc{
%	%Javier de la Bodega\\
%	Department of Mathematics\\
%	Faculty of Science and Technology\\
%	Euskal Herriko Unibertsitatea\\
%	Barrio Sarriena, s/n\\
%	48940 Leioa (Bizkaia), Spain\\}
%	\texttt{javier.delabodega@ehu.eus}
%\end{flushright}
%\vspace{4em}
%\noindent
%\textsc{Javier de la Bodega.} \\ Department of Mathematics, Faculty of Science and Technology, Euskal Herriko Unibertsitatea. Barrio Sarriena s/n, 48940 Leioa (Bizkaia), Spain. \texttt{javier.delabodega@ehu.eus}
%
%\begin{flushright}
%	\vspace{6em}
%	\textsc{
%		Javier de la Bodega}\\
%		Department of Mathematics\\
%		Faculty of Science and Technology\\
%		Euskal Herriko Unibertsitatea\\
%		Barrio Sarriena, s/n\\
%		48940 Leioa (Bizkaia), Spain\\
%	\texttt{javier.delabodega@ehu.eus}
%\end{flushright}

\vspace*{8em}

\noindent
\textsc{Javier de la Bodega} \vspace{0.4em} \\
Euskal Herriko Unibertsitatea, Faculty of Science and Technology, Department of Mathematics. Barrio Sarriena s/n, 48940 Leioa (Bizkaia), Spain. \vspace{0.2em} \\
\texttt{javier.delabodega@ehu.eus}
	
\end{document}